\let\ORIlabel\label
\let\ORIrefstepcounter\refstepcounter
\AddToHook{package/hyperref/before}{
   \let\label\ORIlabel 
   \let\refstepcounter\ORIrefstepcounter}
\documentclass[final,onefignum,onetabnum]{siamart220329}

\usepackage{amssymb,amsfonts, amsmath} % 
\usepackage{bm}
\usepackage{todonotes}
\usepackage{mathtools, relsize}
\usepackage{mathrsfs}
\usepackage{multirow,booktabs}
\usepackage{cancel}
\usepackage{xcolor}
\usepackage{pgfplots}
\usepackage{tikz}
\usepgfplotslibrary{fillbetween}
\usetikzlibrary{pgfplots.groupplots}
\pgfplotsset{compat=1.13}
\makeatletter

\newcommand{\R}{\ensuremath{\mathbb{R}}}

\newtheorem{remark}[theorem]{Remark}
\newtheorem{example}[theorem]{example}

\usepackage{enumitem}
\setlist[itemize]{topsep=-2pt,itemsep=0pt,leftmargin=15.0pt}

\newcommand{\name}{{RSVT$_{rec}$}}

\usepackage{pgfplots}
\usepackage{graphicx,epstopdf} 
\usepackage{tikz}
\usepackage{subcaption}
\usepackage{algorithm}
\usepackage{algpseudocode}
\usepackage{algorithmicx}
\usepackage{caption}
\usepackage[toc,page]{appendix}

\usetikzlibrary{shapes.geometric}

\definecolor{matlabred}{rgb}{0.9047,    0.1918,    0.1988}
\definecolor{matlabblue}{rgb}{0.2941    0.5447    0.7494}
\definecolor{matlabgreen}{rgb}{	0.3718    0.7176    0.3612}
\definecolor{matlaborange}{rgb}{1.0000    0.5482    0.1000}

\usepackage{algpseudocode}
\algnewcommand{\LineComment}[1]{\Statex \(\%\) \small \textit{#1} \(\%\)}

\Crefname{ALC@unique}{Line}{Lines}
\usepackage{algorithm}
\title{Randomized Singular Value Thresholding for Large-scale Matrix Completion\thanks{Version of \today}}
\author{Stefania Bellavia\thanks{Dipartimento di Ingegneria Industriale, Universit\`a degli Studi di Firenze, Viale Morgagni, 40/44, 50134 Florence, Italy, {\tt \{stefania.bellavia,margherita.porcelli\}@unifi.it}. Members of the INdAM Research Group GNCS and of the SIMAI-OPTIMA Activity Group.} \and  Lisa Bertini\thanks{Dipartimento di Ingegneria dell'Informazione, Universit\`a degli Studi di Firenze, Via di S. Marta 3, 50139 Florence, Italy, {\tt lisa.bertini@unifi.it}. Member of the INdAM Research Group GNCS.} \and Davide Palitta\thanks{Dipartimento di Matematica and (AM)$^2$,
Alma Mater Studiorum Universit\`a di Bologna,
Piazza di Porta San Donato  5, I-40127 Bologna, Italy,
{\tt davide.palitta@unibo.it}. Member of the INdAM Research Group GNCS.}
 \and Margherita Porcelli$^\dag,$\thanks{ISTI--CNR, Via Moruzzi 1, Pisa, Italia}
 }

\ifpdf
\hypersetup{ pdftitle={Subspace-conjugate residual} }
\fi

\begin{document}
\maketitle

\renewcommand{\thefootnote}{\fnsymbol{footnote}}
\maketitle \pagestyle{myheadings} \thispagestyle{plain}
\markboth{S.\ BELLAVIA, L.\ BERTINI, D.\ PALITTA, M.\ PORCELLI} 
{RANDOMIZED SVT FOR LARGE-SCALE MATRIX COMPLETION}

%% ------------------------------------------------------------------
%% ABSTRACT
%% ------------------------------------------------------------------

\begin{abstract}
Matrix completion is a classic problem in data science. Given a matrix with a number of missing entries, the goal is to accurately reconstruct the entire original matrix itself. To this end, several strategies have been proposed in the literature with the Singular Value Thresholding algorithm (SVT) being one of the most prominent ones. From a computational point of view, the main bottleneck of SVT is the computation of a singular value decomposition (SVD) at each iteration.
Emerging randomization-based strategies have been adopted to lower the cost of these SVDs. However, to the best of our knowledge, no convergence analysis of the overall iterative method has ever been performed.  The first contribution of this paper fills this gap. In particular, we provide the right theoretical framework to study the convergence behaviour of SVT in case of
inexact SVDs affected by random noise. By building upon our novel results, we also design new, competitive implementations of the randomized singular value thresholding algorithm (RSVT) 
able to keep the error bounded below a certain threshold
 while significantly reducing the standard SVT running time. A panel of numerical results showcases the potential of our novel approach.
\end{abstract}



\section{Introduction}
Given a matrix $A \in \mathbb{R}^{n_1 \times n_2}$ with a number of unknown entries, so-called {\em matrix completion} techniques aim at reconstructing the entire matrix $A$.
This is in general impossible without additional information or structural assumptions, especially if the number $m$ of available entries is much smaller than $n_1n_2$. One of such assumptions is to consider an underlying low-rank structure of $A$. This is not as restrictive as it may seem as in many applications like, e.g., recommendation systems \cite{survey1} and time series imputation \cite{silei2023recovering}, $A$ has indeed low (numerical) rank.
 In this framework, we can cast the matrix completion problem as follows:
\begin{equation}\label{matcompl-rank}
    \begin{aligned}
\min_{X\in\mathbb{R}^{n_1\times n_2}} \quad \text{rank}(X) \quad \text{s.t.} \quad \mathcal{P}_{\Omega}(X) = \mathcal{P}_{\Omega}(A),
    \end{aligned}
\end{equation}
where $\mathcal P_\Omega(X)=\sum_{(i,j)\in\Omega}e_ie_i^TXe_je_j^T$ and $\Omega = \{ (i,j) \ | \ A_{ij} \mbox{ known} \}$.

In the literature a multitude of methods have been proposed to solve~\eqref{matcompl-rank}. 
These span from Riemannian optimization methods \cite{boumal2015low,goyens2023nonlinear,vandereycken2013low} to methods based on the formulation of (\ref{matcompl-rank}) as a nonconvex feasibility problem \cite{bellavia2025inexact, wang2021fast}, from strategies based on matrix factorizations \cite{Relu26,kim2020deep,LMaFit} to methods employing the reformulation as a  nuclear norm minimization problem \cite{recht2010guaranteed}; see also the survey papers \cite{survey1,survey2}
and the references therein.
In this work, we focus on the \textit{Singular Value Thresholding} (SVT) algorithm~\cite{cai2010singular}, which belongs to the last class of methods mentioned above.
In particular, SVT tackles a reformulation 
 of~\eqref{matcompl-rank} where the objective function $\text{rank}(X)$ is replaced by its convex envelope, i.e., the nuclear norm. 
  More specifically, in place of~\eqref{matcompl-rank}, SVT aims at solving 
the following relaxed optimization problem\footnote{
SVT is not the only available algorithm solving (\ref{matcompl-nn}); see, e.g.,
\cite{cai2010singular,fpca,apgl,jacek1,jacek2,loraine,
liu2010interior,wang2025solving}.
}
\begin{equation}\label{matcompl-nn}
 \begin{aligned}
 \min_{X\in\mathbb{R}^{n_1\times n_2}} \quad \| X \|_*  \quad \text{s.t.} \quad \mathcal{P}_{\Omega}(X) = \mathcal{P}_{\Omega}(A),
   \end{aligned}
\end{equation} 
 where $\|X \|_*:=\sum_{i=1}^{\text{rank}(X)}\sigma_i(X)$ and $\sigma_i(X)$ denotes the $i$-th singular value of $X$; see, e.g.,~\cite{CandesRecht2009}.
 
A well-known drawback of SVT is the need of computing a SVD at each iteration.
To reduce the overall computational burden, these SVDs are often approximated by means of an iterative method, like the Lanczos bidiagonalization scheme; see, e.g.,~\cite{cai2010singular} and the recent work~\cite{nostroDet} where the convergence properties of the overall algorithm are analyzed. 
In this work we consider the case where 
 cutting-edge randomization-based techniques for SVD-like approximations, like the celebrated randomized SVD (RSVD)~\cite{halko2011finding}, are adopted to approximate the expensive SVDs needed by SVT. If including RSVD within SVT is straightforward~\cite{oh2015fast}, proving the convergence of the overall numerical scheme is far from trivial. We thus start 
from providing the right framework for analyzing variants of SVT where the SVDs are approximated and affected by stochastic error. 
We also show that adopting the plain RSVD scheme often leads to a non convergent SVT method in practice. Equipping RSVD with rather expensive power iterations turns out to be crucial to consistently reduce  the expected value of the  error,  as predicted by our novel analysis. We also design a cheaper alternative making use of subspace recycling combined with a few power iterations, if necessary. Also for this variant we provide on-point theoretical analysis
in expectation of its
asymptotic behaviour. 
A panel of numerical results showcases the effectiveness of this latter SVT variant in achieving accuracy records similar to those of the standard SVT algorithm while significantly reducing running times. 

Throughout the paper we adopt the following notation. Lower case letter ($x$) will denote vectors, upper case letters ($X$) matrices, and lower case Greek letters ($\alpha$) scalars. 
For $x \in \mathbb{R}^p$, $\operatorname{diag}(x)$ denotes the diagonal matrix whose main diagonal contains the entries of $x$. The matrix inner product is defined as 
$\langle A, B \rangle = \operatorname{trace}(B^T A)$ for matrices of conforming dimensions and $\|X\|_F^2:=\langle X, X \rangle$ is the Frobenius norm of $X$. $\|X\|_2$ denotes the spectral norm of $X$ and $\sigma_i(X)$ is the $i$th singular values of the latter matrix. Throughout this work, we adopt a MATLAB-like notation for matrix indexing; specifically, for any matrix $A$, $A(:, 1:j)$ denotes the matrix collecting the first $j$ columns of $A$.

\subsection*{Contributions}
The contributions of this work can be summarized as follows:
\vspace*{0.1cm}
\begin{itemize}
  \item Convergence analysis in expectation of SVT with inexact SVD computations affected by random noise. We show that the method does not converge to the exact solution, but rather converges to a neighborhood of it.  This applies to existing SVT implementations where the SVDs
        are approximated by RSVD.
        \item SVT with RSVD equipped with power iterations and related analysis.
        \item SVT with RSVD equipped with subspace recycling and related analysis.
               \end{itemize}
\vspace{0.3cm}
\noindent
Here is a synopsis of the paper. In section~\ref{sec_SVT} we report background material on the SVT algorithm and some of its properties.  Section~\ref{sec_inexactSVT} sees one of the main contributions of this paper. Indeed, in this section we analyze the asymptotic behaviour of   SVT where  the computation the SVDs is affected by random noise. Another important contribution of this work is given by the algorithmic developments presented in section~\ref{sec_RSVT} where we design and analyze a series of randomization-based variants of SVT of increasing efficiency.
We start by recalling the basic structure of RSVD in section~\ref{sec_RSVD}. We propose a basic implementation of SVT equipped with plain RSVD in section~\ref{Basic RSVT} and then consider the employment of RSVD with power iterations (section~\ref{RSVT with power iterations}) and an SVT variant exploiting RSVD and subspace recycling (section~\ref{sec:RSVT_Recycling}). The convergence behaviour of all these variants is studied in expectation  by adapting the novel theory coming from section~\ref{sec:Stochastic_convergence_analysis}. A panel of application-oriented numerical results is given in section~\ref{sec_Numerical_results} and the paper ends with section~\ref{sec_Conclusions} where we draw some conclusions.

\section{The SVT algorithm}\label{sec_SVT}
The structure of the SVT algorithm is rather simple. Indeed, given $\tau>0$, a sequence of positive step sizes $\{\delta_k\}_{k\geq1}$, and an initial guess $Y^0$, SVT performs the following steps at each iteration $k$
\begin{equation}\label{Sequences_SVT_alg}
\begin{cases}
X^k = \mathcal S_\tau(Y^{k-1}), \\
Y^k = Y^{k-1} + \delta_k \bigg(\mathcal P_\Omega(A) - \mathcal P_\Omega(X^k)\bigg),
\end{cases}
\end{equation}
where $\mathcal S_\tau:\mathbb{R}^{n_1 \times n_2}\rightarrow\mathbb{R}^{n_1 \times n_2}$ denotes the \textit{singular value thresholding operator} (or shrinkage operator). More precisely, for a matrix $A\in\mathbb{R}^{n_1\times n_2}$, if $A=U\Sigma V^T$ denotes its SVD, then $\mathcal{S}_\tau(A)$ is defined as follows 
 \begin{equation*}%\label{Operator_shrinkage}
    \mathcal S_\tau(A) = U\mathcal S_\tau(\Sigma) V^T, \qquad
     \mathcal S_\tau(\Sigma) := \text{diag}((\sigma_1(A) - \tau)_+,\ldots,(\sigma_n(A) - \tau)_+),
 \end{equation*}
 where $n:=\min\{n_1,n_2\}$ and $(t)_+:=\max(t,0)$.
 
In~\cite[Theorem 4.2]{cai2010singular} it has been shown that the sequence
 $\{X^k\}$ computed by SVT is guaranteed to converge to the unique solution of
 \begin{equation}\label{PB_SVT}
\begin{aligned}
    \min_{X\in\mathbb{R}^{n_1\times n_2}}& \ \ f_\tau(X)=\tau\|X\|_*+\frac{1}{2}\|X\|^2_F  \quad \text{s.t.} \quad \mathcal{P}_{\Omega}(X) = \mathcal{P}_{\Omega}(A),
\end{aligned}
\end{equation}
provided that $0 < \inf \delta_k \leq \sup \delta_k < 2$. Moreover, the solution to~\eqref{PB_SVT} converges to the solution of the formulation \eqref{matcompl-nn} with minimum Frobenius norm as $\tau$ tends to infinity; see~\cite[Theorem 3.1]{cai2010singular}.

We report in Algorithm \ref{alg:svt} the details of the SVT algorithm that will constitute the basis of the SVT variants proposed in this work. From a computational perspective, evaluating the full SVD at every iteration of Algorithm~\ref{alg:svt} is very costly, and often infeasible, especially for large-scale matrices. This can be avoided by using (deterministic) iterative methods for approximating the truncated SVD of $Y^{k-1}$; a suitable analysis can be found in \cite{nostroDet}. In this paper, we rather analyze the case where these SVDs are approximated by randomization-based methods, like RSVD, thus introducing a stochastic error in the computation of $\mathcal{S}_\tau(Y^{k-1})$. In the next section we present a thorough convergence analysis for the general case where the outputs of the SVD computations are inexact and affected by stochastic error. We then specialize these results to the case of SVT equipped with RSVD (or a variant thereof).

\begin{algorithm}[t!]
    \caption{Singular Value Thresholding Algorithm (SVT)}
    \label{alg:svt}
    \begin{algorithmic}[1]
        \Require Sample set $\Omega$, observed entries $\mathcal P_{\Omega}(A)$, a sequence of step sizes $\{ \delta_k \}$, threshold parameter $\tau$, tolerance $tol$, max. iteration count $k_{max}$, initial guess $Y^0$
        \Ensure $X^{opt}$
        \For {$k = 1, 2, \dots, k_{max}$}
        \State Compute $\mathcal S_{\tau}(Y^{k-1})=U^{k-1}\mathcal S_{\tau}(\Sigma^{k-1})(V^{k-1})^T$ via the SVD of $Y^{k-1}=U^{k-1}\Sigma^{k-1}(V^{k-1})^T$
            \State Set $p_k := \max\{j : \sigma_j\left(\mathcal S_\tau(Y^{k-1})\right) > 0\}$
            \State Set $X^k := U^{k-1}(:,1:p_k)\mathcal{S}_\tau(\Sigma^{k-1})(1:p_k,1:p_k)(V^{k-1}(:,1:p_k))^T$
            \If {$\|\mathcal P_\Omega(X^k) - \mathcal P_\Omega(A)\|_F / \|\mathcal P_\Omega(A)\|_F < tol$} 
                \State \textbf{break}
            \EndIf
            \State Set $Y^k = Y^{k-1} + \delta_k \bigg(\mathcal P_\Omega(A) -\mathcal P_\Omega(X^k)\bigg)$
        \EndFor
        \State \textbf{return} $X^{opt} = X^k$
    \end{algorithmic}
\end{algorithm}

\section{
SVT with random noise and its convergence analysis}\label{sec_inexactSVT}

In this section, we present and analyze the convergence of the SVT method when the computation of the soft-thresholding operator $\mathcal S_\tau$ in (\ref{Sequences_SVT_alg}) is affected by stochastic error yielding in fact an inexact version of SVT. 

Our analysis builds upon the one proposed in~\cite{lei2019analysis}, adapting the latter to a stochastic framework. To this end, we first recall some definitions and properties from~\cite{lei2019analysis}.
\begin{definition}[Sampling operator]
We denote by $\mathcal{A}\colon\mathbb{R}^{n_1\times n_2}\to\mathbb{R}^m$ the sampling
operator that maps a matrix $X$
to the vector of its entries indexed by $\Omega$. Its adjoint
$\mathcal{A}^*\colon\mathbb{R}^m\to\mathbb{R}^{n_1\times n_2}$ places the entries of a
vector in the positions indexed by $\Omega$ and fills the remaining ones with zeros.
\end{definition}
The operators $\mathcal{A}$ and $\mathcal{A}^*$ satisfy $\mathcal P_\Omega=\mathcal{A}^*\mathcal{A}$
and $\mathcal{A}\mathcal{A}^*=I_m$, where $I_m$ is the identity on $\mathbb{R}^m$. In
particular, $\|\mathcal{A}\|_2=\|\mathcal{A}^*\|_2=1$. Moreover, setting
$b:=\mathcal{A}(A)\in\mathbb{R}^m$, the constraint $\mathcal P_\Omega(X)=\mathcal P_\Omega(A)$ in~\eqref{matcompl-nn} can be
written equivalently as $\mathcal{A}(X)=b$.
Similarly, problem (\ref{PB_SVT}) can be rewritten as follows 
\begin{equation}\label{PB_SVT_A}
\begin{aligned}
\min_{X\in\mathbb{R}^{n_1\times n_2}}& \ \ f_\tau(X)=\tau\|X\|_*+\frac{1}{2}\|X\|^2_F  \quad \text{s.t.} \quad  \mathcal{A}(X) = b.
\end{aligned}
\end{equation}
together with its Lagrangian dual problem 
\begin{equation}\label{eq_def_G}
            \min_{\lambda\in \mathbb{R}^m}G(\lambda), \qquad G(\lambda):=f_\tau^*\left(\mathcal A^*(\lambda)\right)-\langle \lambda,b\rangle.
        \end{equation}
The function $f_\tau^*: \mathbb{R}^{n_1\times n_2}\to\mathbb{R}$ in (\ref{eq_def_G}) is the Fenchel conjugate of $f_\tau$ defined as 
$f_\tau^{*}(Y)=\sup_{X\in \mathbb{R}^{n_1\times n_2}}\big[\langle X,Y\rangle - f_\tau(X)\big]$;
see e.g. \cite{borwein2006convex}\footnote{See also Item (a) in Lemma \ref{lemma_properties} for some properties of the functions $f_\tau$ and $f^*_\tau$.}.

By following the notation introduced above, the sequences defined in~\eqref{Sequences_SVT_alg} takes the form 
\begin{equation*}
\begin{cases}
    X^k&=\mathcal S_\tau(Y^{k-1}),\\
    Y^k&=Y^{k-1}+\delta_k \mathcal A^*(b- \mathcal A(X^k)).
\end{cases}
\end{equation*}

The following lemma summarizes the key properties of the dual function $G$ and its stationary points (see the Appendix for the proof).

\begin{lemma}\label{lemma_lambda_opt}
Let $X^*$ solve \eqref{PB_SVT_A} and let $G$ be as in \eqref{eq_def_G}. Then
\begin{itemize}\itemsep0pt
\item[i)] there exists $\lambda^*$ such that
\begin{equation}\label{eq_char_lambda*}
\mathcal{A}^*(\lambda^*)\in\partial f_\tau(X^*),
\end{equation}
and $\lambda^*$ is a stationary point of $G$;
\item[ii)] $G$ is $L$-strongly smooth with $L=1$, and $\nabla G(\lambda)=\mathcal{A}(\mathcal{S}_\tau(\mathcal A^*(\lambda)))-b$.
\end{itemize}
\end{lemma}

We can now define the Stochastic Inexact SVT method by introducing the sequences 
\begin{equation}\label{Sequences_SVT_st}
\begin{cases}
     \widetilde{X}^k&=\mathcal S_\tau(\widetilde{Y}^{k-1})+\mathbb{X}^k,\\
    \widetilde{Y}^k&=\widetilde{Y}^{k-1}+\delta_k \mathcal A^*(b- \mathcal A(\widetilde{X}^k)),
\end{cases}
\end{equation}
where the error matrix $\mathbb{X}^k$ is a random variable and consequently, $\widetilde{X}^k$ and $\widetilde{Y}^k$ are random variables, as well. Hence, the  method generates a random process $\big\{\mathbb{X}^k,\widetilde{X}^k, \widetilde{Y}^k\big\}$.
Associated with this process, we define the $\sigma$-algebra induced by the random variables $\mathbb{X}^i,\widetilde{X}^i, \widetilde{Y}^i$, with $\widetilde{Y}^0=0$, for all $i\leq k$, i.e.,  $\mathcal{F}_k=\sigma \big(\mathbb{X}^0, \mathbb{X}^1\dots,\mathbb{X}^k\big).
$
Notice that the variables $\widetilde{X}^k$ and $\widetilde{Y}^k$ are measurable with respect to $\mathcal{F}_{k-1}$.

\subsection{Stochastic convergence analysis}\label{sec:Stochastic_convergence_analysis}
In this section, we first state the main theorem, which bounds the distance between the iterates of the Stochastic Inexact SVT method and the optimal solution in terms of the stochastic error $\mathbb{X}^k$ induced by the inexact SVD computation. Then, we establish several auxiliary lemmas and finally present the proof of the main theorem.

\begin{theorem}\label{th_conv_st}
For any realization of $\{\mathbb{X}^k\}$, let $\{\widetilde{X}^k\}$ be as in \eqref{Sequences_SVT_st}, $X^*$ the solution of \eqref{PB_SVT_A}, and $\lambda^*$ as in Lemma \ref{lemma_lambda_opt}. If the step sizes satisfy
\begin{equation}\label{eq:deltak_condition}
0\le\delta_k\le\frac{1}{2}\quad\text{for all }k\ge1,
\end{equation}
then, for any $T\ge1$,
{\small
\begin{equation}
\mathbb E\big[\|\widetilde X^{T+1}-X^*\|_F^2\big]
\le \frac{4}{\beta_T}\Big(\|\lambda^*\|_2^2+\sum_{i=1}^T\mathbb E\left [\|\mathbb X^i\|_F^2\right ]\Big)
+4\sum_{i=1}^T\delta_i\big(\tfrac12+\delta_i\big)\mathbb E\left [\|\mathbb X^i\|_F^2\right ]+2\,\mathbb E\left [\|\mathbb X^{T+1}\|_F^2\right ],\label{eq_bound_con_st}
\end{equation}
}
where
\begin{equation}\label{eq:betaT}
\beta_T\coloneqq\sum_{k=1}^T\frac{(2-\delta_k)\delta_k}{\pi_{k+1}}, \qquad
%\end{equation}
%\begin{equation}\label{eq:pik}
\pi_1\coloneqq1,\qquad \pi_k\coloneqq\prod_{j=1}^{k-1}\big(1+2\delta_j^2\big),\ k>1.
\end{equation}
\end{theorem}

Starting from $\lambda^1 = 0$, let us define the sequence $\{\lambda^k\}_{k\in\mathbb{N}}$ as follows
\begin{equation}\label{eq_lambda_update}
\lambda^{k+1}=\lambda^k-\delta_k (\nabla G(\lambda^k)+\mathcal A(\mathbb X^k)), \quad k>1.
\end{equation}
We can interpret $\mathcal A(\mathbb X^k)$ as the error in the computation of the gradient of $G$ due to the inexact SVD, that is
the sequence  $\{\lambda^k\}_{k\in\mathbb{N}}$ is obtained by applying a stochastic gradient method to problem \eqref{eq_def_G}.

The following lemma shows that the
sequence $\{\widetilde Y^k\}_{k\geq 1}$ in~\eqref{Sequences_SVT_st} is exactly the image of
$\{\lambda^{k+1}\}_{k\in\mathbb{N}}$ through the adjoint operator
$\mathcal{A}^*$ for any realization. This allows us to study the convergence of
$\{\widetilde X^k,\widetilde Y^k\}_{k\in\mathbb{N}}$ by analyzing the convergence of a stochastic gradient
method in the dual space.

\begin{lemma}\label{lemma_car_Y_lambda}
For any realization of $\{\mathbb{X}^k\}$, let $\{\widetilde{X}^k,\widetilde{Y}^k\}$ and $\{\lambda^k\}$ be as in \eqref{Sequences_SVT_st} and \eqref{eq_lambda_update}, respectively. Then, for all $k\ge0$,
\begin{equation}\label{eq:car_Y_lambda}
\widetilde{Y}^k=\mathcal{A}^*(\lambda^{k+1}).
\end{equation}
\end{lemma}

\begin{proof}
    Recall that $\lambda^1 = 0$, $\widetilde Y^0 = 0$. For any realization of the sequence $\{\mathbb X^k\}_{k\in\mathbb N}$ we can  argue by induction on $k$ as follows.

    \textsc{Base case} ($k=0$) We have $\widetilde Y^0 = 0 = \mathcal{A}^*(0) = \mathcal{A}^*(\lambda^1)$.
    
    \textsc{Inductive step} Let $k\ge 1$ and assume that $\widetilde Y^{k-1} = \mathcal{A}^*(\lambda^{k})$.
We prove that $\widetilde Y^{k} = \mathcal{A}^*(\lambda^{k+1})$.
By the definition of $\lambda^{k+1}$ and the linearity of $\mathcal{A}^*$,
{\small
\begin{align*}
    \mathcal{A}^*(\lambda^{k+1})
    =&\; \mathcal{A}^*(\lambda^k) - \delta_k\, \mathcal{A}^*\big(\nabla G(\lambda^k) + \mathcal{A}(\mathbb X^k)\big)\\
    =&\; \mathcal{A}^*(\lambda^k) - \delta_k\, \mathcal{A}^*\Big(\mathcal{A}\big(S_\tau(\mathcal{A}^*(\lambda^k))\big) - b + \mathcal{A}(\mathbb X^k)\Big),
\end{align*}
}
where we used ii) of Lemma \ref{lemma_lambda_opt}. By the inductive hypothesis, $\mathcal{A}^*(\lambda^k)=\widetilde Y^{k-1}$, using the definition of $\widetilde X^k$ and  $\widetilde Y^k$ in \eqref{Sequences_SVT_st}, the induction is concluded as  
{\small
\begin{align*}
    \mathcal{A}^*(\lambda^{k+1})
    &= \widetilde Y^{k-1} - \delta_k\, \mathcal{A}^*\Big(\mathcal{A}\big(S_\tau(\widetilde Y^{k-1}) + \mathbb X^k\big) - b\Big)= \widetilde Y^{k-1} - \delta_k\mathcal{A}^*\big(\mathcal{A}(\widetilde X^{k}) - b\big)=\widetilde Y^{k}.
\end{align*}}
\end{proof}
The following lemma establishes a key bound on the distance between the iterates $\widetilde X^k$ and the optimal solution $X^*$ in terms of the dual function $G$ and the error $\|\mathbb{X}^k\|_F$.
\begin{lemma}\label{lemma_dis_G_diff}
For any realization of $\{\mathbb X^k\}$, let $\{\widetilde{X}^k,\widetilde{Y}^k\}$ and $\{\lambda^k\}$ be as in \eqref{Sequences_SVT_st} and \eqref{eq_lambda_update}, $X^*$ the solution of \eqref{PB_SVT_A}, and $\lambda^*$ as in part (i) of Lemma \ref{lemma_lambda_opt}. Then, for any $k\ge1$,
\begin{equation}\label{eq:bounderrG}
\|\widetilde{X}^k-X^*\|_F^2\le 4\big(G(\lambda^k)-G(\lambda^*)\big)+2\|\mathbb{X}^k\|_F^2.
\end{equation}
\end{lemma}
\begin{proof}
From \cite[Proposition 3.3.4]{borwein2006convex}, we have that for any $X$ and any $Y\in \partial f_\tau(X)$
the Fenchel conjugate of $f_\tau$ takes the form
    \begin{equation}\label{eq_char_fenchel_ft}
        f_\tau^*(Y)=\langle X,Y\rangle-f_\tau(X).
    \end{equation}
    Let us define $Y^* = \mathcal{A}^*(\lambda^*)$ where $\lambda^*$ is defined in Lemma \ref{lemma_lambda_opt} and note that by \eqref{eq_char_lambda*} we have that $Y^*\in \partial f_\tau(X^*)$. 

    For any realization of $\{\mathbb X^k\}$, we observe that  $\widetilde{Y}^{k-1}\in \partial f_\tau\left(\widetilde{X}^k-\mathbb{X}^k\right)$. Indeed, by the properties of the thresholding operator (see e.g.~\cite{cai2010singular}) the following identity holds:
\begin{equation*}
   \mathcal S_\tau(\widetilde Y^{k-1})= \operatorname{arg}\min_{X\in \mathbb{R}^{n_1\times n_2}}\frac{1}{2}\|X-\widetilde Y^{k-1}\|^2_F+\tau\|X\|_*,
\end{equation*}
and then the optimality implies that $0\in \widetilde{X}^k-\mathbb{X}^k - \widetilde Y^{k-1} + \tau \partial\|\widetilde{X}^k-\mathbb{X}^k\|_*$ where we substituted $\mathcal S_\tau(\widetilde Y^{k-1})=\widetilde{X}^k-\mathbb{X}^k$. Therefore $\widetilde Y^{k-1}\in \partial f_\tau\left(\widetilde{X}^k-\mathbb{X}^k\right)$.

By expressing 
     the Bregman distance\footnote{See Definition~\ref{def_Bregman_dis}.}%and Lemma~\ref{lemma_properties} in the Appendix
     between $X^*$ and $\widetilde X^k-\mathbb X^k$ under $f_\tau$ and $\widetilde Y^{k-1}\in \partial f_\tau\left(\widetilde{X}^k-\mathbb{X}^k\right)$, we obtain
    \begin{align*}
         D_{f_\tau}^{\widetilde Y^{k-1}}(X^*,\widetilde X^k-\mathbb X^k)&=f_\tau (X^*)-f_\tau (\widetilde X^k-\mathbb X^k)-\langle X^*-\left(\widetilde X^k-\mathbb X^k\right),\widetilde Y^{k-1}\rangle.
    \end{align*}
Summing and subtracting the term $\langle X^*,Y^*\rangle$ and using  \eqref{eq_char_fenchel_ft} twice (once with $Y = \widetilde Y^{k-1}$ and once with $Y = Y^*$), we get that 
      \begin{align*}
         D_{f_\tau}^{\widetilde Y^{k-1}}(X^*,\widetilde X^k-\mathbb X^k)
         &=f_\tau^*(\widetilde Y^{k-1})-f_\tau^*( Y^*)+\langle X^*,Y^*-\widetilde Y^{k-1}\rangle.
    \end{align*}
    
    Using \eqref{eq:car_Y_lambda} in Lemma \ref{lemma_car_Y_lambda} and the definition of $Y^*$, the following equalities hold
    \begin{align*}
        D_{f_\tau}^{\widetilde Y^{k-1}}(X^*,\widetilde X^k-\mathbb X^k)&=f_\tau^*\left(\mathcal A^*(\lambda^k)\right)-f_\tau^*\left(\mathcal A^*(\lambda^*)\right)-\langle \mathcal A^*\left(\lambda^k-\lambda^*\right),X^*\rangle,
    \end{align*}
    and summing and subtracting $\langle \lambda^k-\lambda^*,b\rangle$  we get
  \begin{align*}
        D_{f_\tau}^{\widetilde Y^{k-1}}(X^*,\widetilde X^k-\mathbb X^k)
        &=G(\lambda^k)-G(\lambda^*)+\langle \lambda^k-\lambda^*,b-\mathcal A(X^*)\rangle=G(\lambda^k)-G(\lambda^*),
    \end{align*}
  where we used the definition of $G$ \eqref{eq_def_G} and the fact that $X^*$ satisfies the constraint $\mathcal A(X^*)=b$.
    By applying Lemma \ref{lemma_properties} part (b), we obtain
    \begin{align*}
        \|\widetilde X^{k}- X^*\|^2_F&=\|\widetilde X^{k}-\mathbb X^{k}- X^*+\mathbb X^{k}\|^2_F\leq 2\|\widetilde X^{k}-\mathbb X^{k}- X^*\|^2_F+2\|\mathbb X^{k}\|^2_F\\
    &\leq 4 D_{f_\tau}^{\widetilde Y^{k-1}}\left(\widetilde X^{k}-\mathbb X^{k}, X^*\right)+2\|\mathbb X^{k}\|^2_F=4G(\lambda^{k})-4G(\lambda^*)+2\|\mathbb X^{k}\|^2_F.
    \end{align*}
\end{proof}

The following lemma provides, for any realization, a bound on the possible increase of  the function $G$  along the iterates $\lambda^k$, that will be exploited in the proof of  Theorem~\ref{th_conv_st}.
\begin{lemma}\label{lemma_G_decres}
For any realization of $\{\mathbb{X}^k\}$, let $G$ be as in \eqref{eq_def_G}. If $\{\delta_k\}$ satisfies \eqref{eq:deltak_condition}, then for any $\lambda^k$, $k\ge1$, defined in \eqref{eq_lambda_update},
\begin{equation}\label{eq_G_decres}
G(\lambda^{k+1})\le G(\lambda^{k})+\delta_k\big(\tfrac12+\delta_k\big)\|\mathbb X^k\|_F^2.
\end{equation}
\end{lemma}
\begin{proof}
Since the function $G$ is L-strongly smooth with $L=1$ (see  Lemma~\ref{lemma_lambda_opt}), applying  e.g.~\cite[Lemma 3]{lei2019analysis}, we have, for any $k \geq 1$,
\begin{align*}
    G\left(\lambda^{k+1}\right)&\leq G\left(\lambda^{k}\right)+\langle \lambda^{k+1}-\lambda^k,\nabla G(\lambda^k)\rangle +\frac{1}{2}\|\lambda^{k+1}-\lambda^k\|_2^2.
\end{align*}
Using the definition \eqref{eq_lambda_update} of the sequence $\{\lambda^k\}$,  the following inequality holds
\begin{equation*}
    G\left(\lambda^{k+1}\right)\leq G\left(\lambda^{k}\right)-\delta_k\|\nabla G(\lambda^k)\|^2_2-\delta_k\langle\nabla G(\lambda^k),\mathcal A(\mathbb X^k)\rangle+\delta^2_k\|\nabla G(\lambda^k)\|^2_2+\delta^2_k\|\mathcal A(\mathbb X^k)\|_2^2.
\end{equation*}
Since $-a \leq |a|$ for any scalar $a$, we obtain
{\small
\begin{align*}
    G\left(\lambda^{k+1}\right)
    &\leq G\left(\lambda^{k}\right)-\delta_k\|\nabla G(\lambda^k)\|^2_2+\delta_k|\langle\nabla G(\lambda^k),\mathcal A(\mathbb X^k)\rangle|+\delta^2_k\|\nabla G(\lambda^k)\|^2_2+\delta^2_k\|\mathcal A(\mathbb X^k)\|_2^2\\
    &\leq G\left(\lambda^{k}\right)-\delta_k\left(\frac{1}{2}-\delta_k\right)\|\nabla G(\lambda^k)\|^2_2+\delta_k\left(\frac12+\delta_k\right)\|\mathcal A(\mathbb X^k)\|_2^2,
\end{align*}
}
where for the last inequality we use the Young inequality\footnote{For any vectors $a$, $b$ and $\epsilon>0$, it holds $|\langle a,b\rangle|\leq 1/2(\epsilon\|a\|^2+\frac{\|b\|^2}{\epsilon})$.} with $\epsilon=1$ to bound the inner product $|\langle\nabla G(\lambda^k),\mathcal A(\mathbb X^k)\rangle|$.
The result follows from the assumption in \eqref{eq:deltak_condition}, which makes the second term negative, and from $\|\mathcal{A}(\mathbb X^k)\|_2 \le \|\mathbb X^k\|_F$.
\end{proof}

The following lemma establishes a recursive bound on the distance between the iterates $\lambda^k$ and $\lambda^*$ in terms of the gap $G(\lambda^k)-G(\lambda^*)$, up to a factor $(1+2\delta_k^2)$ and an error term. This estimate, combined with the previous lemma, is what allows us to conclude the convergence analysis  of the Stochastic Inexact SVT method.
\begin{lemma}\label{lemma_dis_lambda}
For any realization of $\{\mathbb{X}^k\}$, let $\{\lambda^k\}$ be as in \eqref{eq_lambda_update} and $\lambda^*$ as in \eqref{eq_char_lambda*}. If $\{\delta_k\}$ satisfies \eqref{eq:deltak_condition}, then for any $k\ge1$
\begin{equation}\label{eq_lambda_decr}
\|\lambda^{k+1}-\lambda^*\|_2^2\le(1+2\delta_k^2)\|\lambda^{k}-\lambda^*\|_2^2-(2-\delta_k)\delta_k\big(G(\lambda^k)-G(\lambda^*)\big)+(1+2\delta_k^2)\|\mathbb X^k\|_2^2.
\end{equation}
\end{lemma}
\begin{proof}
For any realization of $\{\mathbb{X}^k\}$,  we rewrite the distance $\|\lambda^{k+1}-\lambda^*\|_2^2$ using the definition \eqref{eq_lambda_update} of $\lambda^{k+1}$ and obtain
\begin{align}
    \|\lambda^{k+1}-\lambda^*\|_2^2=&\;\|\lambda^{k}-\lambda^*\|_2^2+\delta_k^2\|\nabla G(\lambda^k)\|^2-2\delta_k\langle\lambda^k-\lambda^*,\nabla G(\lambda^k)\rangle+\delta_k^2\|\mathcal A(\mathbb X^k)\|^2_2 \nonumber\\
    &-2\delta_k\langle\lambda^k-\lambda^*,\mathcal A(\mathbb X^k)\rangle+2\delta^2_k\langle\nabla G(\lambda^k),\mathcal A(\mathbb X^k)\rangle. \label{eq:difflk}
\end{align}
Since $G$ is convex (is defined by the sum of two convex functions) and $1$-strongly smooth (see Lemma~\ref{lemma_lambda_opt}), for any $\lambda,\bar\lambda\in \mathbb R^m$ it holds (see, e.g., Theorem 2.1.5 in~\cite{nesterov2013introductory})
\begin{equation*}
    \|\nabla G(\lambda)-\nabla G(\bar\lambda)\|_2^2\leq\langle\lambda-\bar\lambda,\nabla G(\lambda)-\nabla G(\bar\lambda)\rangle.
\end{equation*}
Then, recalling that $\lambda^*$ is a stationary point of $G$ (see Lemma~\ref{lemma_lambda_opt}), we can apply the property above to $\lambda^k$ and $\lambda^*$, obtaining $\|\nabla G(\lambda^k)\|_2^2\leq \langle\lambda^k-\lambda^*,\nabla G(\lambda^k)\rangle$. Therefore, from (\ref{eq:difflk}) we get
\begin{align*}
\|\lambda^{k+1}-\lambda^*\|_2^2
    \leq&\; \|\lambda^{k}-\lambda^*\|_2^2+(\delta_k-2)\delta_k\langle\lambda^k-\lambda^*,\nabla G(\lambda^k)\rangle+\delta_k^2\|\mathcal A(\mathbb X^k)\|^2_2\\
    &-2\delta_k\langle\lambda^k-\lambda^*,\mathcal A(\mathbb X^k)\rangle+2\delta^2_k\langle\nabla G(\lambda^k),\mathcal A(\mathbb X^k)\rangle\\
    \leq&\; \|\lambda^{k}-\lambda^*\|_2^2+(\delta_k-2)\delta_k\left(G(\lambda^k)-G(\lambda^*)\right)+\delta_k^2\|\mathcal A(\mathbb X^k)\|^2_2\\
    &-2\delta_k\langle\lambda^k-\lambda^*,\mathcal A(\mathbb X^k)\rangle+2\delta^2_k\langle\nabla G(\lambda^k),\mathcal A(\mathbb X^k)\rangle,
    \end{align*}
    where in the last inequality we exploit the convexity and differentiability of $G$, so that 
$\langle\lambda^k-\lambda^*,\nabla G(\lambda^k)\rangle\ge G(\lambda^k)-G(\lambda^*)$, and  the property $(\delta_k-2)\delta_k<0$.

   We continue to estimate $\|\lambda^{k+1}-\lambda^*\|_2^2$ by bounding the two trace products. Noting that $-a,a \le |a|$ for every scalar $a$, we apply Young  inequality, 
choosing $\epsilon=1$ for $|\langle\nabla G(\lambda^k),\mathcal{A}(\mathbb X^k)\rangle|$
and $\epsilon=\delta_k$ for $|\langle\lambda^k-\lambda^*,\mathcal{A}(\mathbb X^k)\rangle|$ obtaining 
    {\small
    \begin{align*}
   \|\lambda^{k+1}-\lambda^*\|_2^2 \leq&\; \|\lambda^{k}-\lambda^*\|_2^2(1+\delta^2_k)+(\delta_k-2)\delta_k\left(G(\lambda^k)-G(\lambda^*)\right)\\
    &+(2\delta_k^2+1)\|\mathcal A(\mathbb X^k)\|^2_2+\delta^2_k\|\nabla G(\lambda^k)\|^2_2\\
    \leq&\;\|\lambda^{k}-\lambda^*\|_2^2(1+2\delta^2_k)-(2-\delta_k) \delta_k\left(G(\lambda^k)-G(\lambda^*)\right)+(2\delta_k^2+1)\|\mathbb X^k\|^2_2,
\end{align*}
}
where we use Lemma \ref{lemma_estimation_grad_G} for the last inequality along with the property $\|\mathcal A\|_2^2\leq 1$. 
\end{proof}

\begin{proof}[Proof of Theorem~\ref{th_conv_st}]
 Dividing the inequality (\ref{eq_lambda_decr}) by the positive scalar $\pi_{k+1}$ defined in (\ref{eq:betaT}) and rearranging the terms we get
\begin{align*}
   & \frac{\|\lambda^{k+1}-\lambda^*\|_2^2}{\pi_{k+1}}-\frac{\|\lambda^{k}-\lambda^*\|_2^2}{\pi_{k}}\leq \frac{\|\mathbb X^k\|^2_2}{\pi_{k}}-\frac{(2-\delta_k)\delta_k\left(G(\lambda^k)-G(\lambda^*)\right)}{\pi_{k+1}}.
\end{align*}
Summing the inequality above over $k=1,\dots,T$, the sequence $\|\lambda^k-\lambda^*\|_2^2/\pi_k$ forms a
telescoping sum yielding
\begin{align*}
    &0\leq \frac{\|\lambda^{T+1}-\lambda^*\|_2^2}{\pi_{T+1}}\leq \frac{\|\lambda^{1}-\lambda^*\|_2^2}{\pi_{1}}-\sum_{k=1}^T\frac{(2-\delta_k)\delta_k\left(G(\lambda^k)-G(\lambda^*)\right)}{\pi_{k+1}}+\sum_{k=1}^T\frac{\|\mathbb X^k\|^2_2}{\pi_{k}},
\end{align*}
and  recalling that $\lambda^1=0$ and $\pi_1=1$, we get
\begin{align}\label{eq:ineqtel}
    & \sum_{k=1}^T\frac{(2-\delta_k)\delta_k\left(G(\lambda^k)-G(\lambda^*)\right)}{\pi_{k+1}}\leq \|\lambda^*\|_2^2+\sum_{k=1}^T\frac{\|\mathbb X^k\|^2_2}{\pi_{k}}.
\end{align}
By Lemma~\ref{lemma_dis_G_diff}, we aim at estimating the difference $G(\lambda^k)-G(\lambda^*)$ in order to
bound  $\|\widetilde{X}^k-X^*\|_F^2$. 
From (\ref{eq:ineqtel}) and using the definition $\beta_T$ in (\ref{eq:betaT}), we obtain
\begin{equation}\label{eq_est_min}
\begin{aligned}
    \min_{1\leq k\leq T}\left(G(\lambda^k)-G(\lambda^*)\right) &\leq \frac{\sum_{k=1}^T\frac{(2-\delta_k)\delta_k\left(G(\lambda^k)-G(\lambda^*)\right)}{\pi_{k+1}}}{\sum_{k=1}^T\frac{(2-\delta_k)\delta_k}{\pi_{k+1}}}\\ & \leq \frac{1}{\beta_T} \left(\|\lambda^*\|_2^2 +\sum_{k=1}^T\frac{\|\mathbb X^k\|^2_2}{\pi_{k}} \right).
    \end{aligned}
\end{equation}
Let $T_*$ be the index defined as
$    G(\lambda^{T_*}) = \min_{1\leq k\leq T}G(\lambda^k).
$
Applying the inequality \eqref{eq_G_decres} recursively up to the index $T_*$, we obtain
\begin{equation*}
    G(\lambda^{T+1})\leq G\left(\lambda^{T_*}\right)+\sum_{i=T_*}^T\delta_{i}\left(\frac{1}{2}+\delta_{i}\right)\|\mathbb X^i\|_2^2,
\end{equation*}
and we can estimate the minimum   as follows
\begin{align*}
    \min_{1\leq k\leq T}G(\lambda^k)&=G(\lambda^{T_*})\geq G(\lambda^{T+1})-\sum_{i=T_*}^T\delta_{i}\left(\frac{1}{2}+\delta_{i}\right)\|\mathbb X^i\|_2^2\\
    &\geq G(\lambda^{T+1})-\sum_{i=1}^T\delta_{i}\left(\frac{1}{2}+\delta_{i}\right)\|\mathbb X^i\|_2^2.
\end{align*}
We apply this inequality to \eqref{eq_est_min} and obtain
\begin{align*}
    G(\lambda^{T+1})-G(\lambda^*)\leq \frac{1}{\beta_T} \left(\|\lambda^*\|_2^2 +\sum_{k=1}^T\frac{\|\mathbb X^k\|^2_2}{\pi_{k}} \right)+\sum_{k=1}^T\delta_{k}\left(\frac{1}{2}+\delta_{k}\right)\|\mathbb X^k\|_2^2.
\end{align*}
 Finally, we obtain the desired result by applying (\ref{eq:bounderrG}) of Lemma \ref{lemma_dis_G_diff} and 
 taking the expectation on both sides.
    \end{proof}

    We now state a corollary which, under stronger assumptions on the step size and additional assumptions on the error, allows us to provide an upper bound  on the sequence $\|\widetilde X^{T+1}- X^*\|^2_F$.

\begin{corollary}\label{Corr_stochasticerror}
    Under the assumptions of Theorem~\ref{th_conv_st}, suppose in addition that
\begin{itemize}
  \item[i)] $ \sum_{k=1}^\infty\delta_k=+\infty$ and
  $ \sum_{k=1}^\infty\delta_k^2<+\infty$,
  \item[ii)] $\sum_{k=1}^\infty\mathbb E\left[\|\mathbb X^k\|_F^2\right]\coloneq  E<+\infty$.
\end{itemize}

Then the error $\mathbb E\left[\|\widetilde X^{T+1}-X^*\|_F\right]$ is bounded for all $T$ and
\begin{equation*}
  \limsup_{T\to+\infty}\mathbb E\left[\|\widetilde X^{T+1}-X^*\|_F^2\right]
   \le4\sum_{k=1}^{\infty}\delta_k\Big(\frac12+\delta_k\Big)\mathbb E\left[\|\mathbb X^k\|_2^2\right]
   \le\ 2E.
\end{equation*}
\end{corollary}

\begin{proof}
We compute the $\limsup$ for $T \rightarrow \infty$ for each term on the right-hand side of the inequality~\eqref{eq_bound_con_st}. 
Recalling the definition of $\beta_T$ in (\ref{eq:betaT}),
we observe that $\lim_{T\to+\infty}\beta_T=+\infty$.
Indeed, since
$ \ln (\pi_{k+1})=\sum_{j=1}^{k}\ln(1+2\delta_j^2)\le2\sum_{j=1}^\infty\delta_j^2=:c<\infty,
$ hence $\pi_{k+1}\le e^{c}$ for every $k$. Moreover $2-\delta_k\ge\frac32$, because
$\delta_k\le\frac12$. Each term of $\beta_T$ is therefore bounded from below by $\frac{3}{2e^c}\delta_k$ and 
\begin{equation*}
  \beta_T=\sum_{k=1}^T\frac{(2-\delta_k)\delta_k}{\pi_{k+1}}
  \ \ge\ \frac{3}{2e^{2\sum_j\delta_j^2}}\sum_{k=1}^T\delta_k.
\end{equation*}
Therefore, $\lim_{T\to+\infty}\beta_T=+\infty$ by  assumption \emph{i)}.

Now, the first term of the right-hand side of the inequality~\eqref{eq_bound_con_st} vanishes as 
$  \limsup_{T\to+\infty}  \frac{4\|\lambda^*\|_2^2}{\beta_T}=0,
$ since $\|\lambda^*\|_2^2$ does not depend on $T$ and $\beta_T\to+\infty$.

Regarding the second term, since $\pi_k\geq 1$ for any $k$ and using the assumption \emph{ii)}, the following inequality holds
\begin{equation*}
    0\leq 4\sum_{k=1}^T\frac{\mathbb E\left[\|\mathbb X^k\|^2_2\right]}{\pi_{k}}\leq 4\sum_{k=1}^T\mathbb E\left[\|\mathbb X^k\|^2_2\right]\leq 4\sum_{k=1}^\infty\mathbb E\left[\|\mathbb X^k\|^2_F\right]=4E.
\end{equation*}
This inequality, together with the fact that $\beta_T$ diverges, allows us to prove that the second term of the right-hand side of the inequality~\eqref{eq_bound_con_st} tends to zero.

For the third term, we notice that $\delta_k(\frac12+\delta_k)\leq\frac12$ for any $k$, hence we have
\begin{equation*}
    4\sum_{k=1}^T\delta_{k}\left(\frac{1}{2}+\delta_{k}\right)\mathbb E\left[\|\mathbb X^k\|_2^2\right]\leq 2\sum_{k=1}^\infty \mathbb E\left[\|\mathbb X^k\|_F^2\right]=2E<+\infty.
\end{equation*}

By assumption \emph{ii)}, $\sum_{k\ge1}\mathbb{E}\left [\|\mathbb X^k\|_F^2\right ]<\infty$, and then $\lim_{T\to +\infty}\mathbb E\left [\|\mathbb X^{T+1}\|_F^2\right ]=0$.
Combining these estimates and passing to the $\limsup$ in \eqref{eq_bound_con_st} yields the thesis.
\end{proof}

Corollary~\ref{Corr_stochasticerror} characterizes the asymptotic behavior of the expected squared error $\mathbb E\left[\|\widetilde X^{T+1}-X^*\|_F^2\right]$ under the diminishing step-size rule~\textit{i)} and the summability condition~\textit{ii)} on the expected SVD perturbations. Formally, for the error series $\sum_{k=1}^\infty \mathbb E\left[\|\mathbb X^k\|_F^2\right] \coloneq E$ to converge, the mean-square perturbations introduced by the randomized SVD must vanish strictly faster than $\mathcal{O}(1/k)$. Under this assumption, the cumulative effect of the noise remains bounded. In the estimate of Theorem~\ref{th_conv_st}, the first two terms likewise vanish asymptotically, whereas the third series converges to a finite constant bounded above by $2E$. Consequently, when $E>0$, the corollary does not ensure exact convergence to $X^*$, but rather establishes an asymptotic error floor governed by the accumulated SVD error $E$. 

\begin{remark}
  The first assumption of Corollary \ref{Corr_stochasticerror} is a condition on the step-sizes only. The requirement
$\sum_k\delta_k^2<+\infty$ keeps the product in $\pi_k$ bounded, while
$\sum_k\delta_k=+\infty$ guarantees that $\beta_T\to+\infty$. An example is
$\delta_k=min(\frac12,\frac1k)$. 
The second assumption is a condition on the error only. In the following sections, we investigate whether the error made by replacing the SVD with the RSVD satisfies these assumptions.
\end{remark}

\section{RSVT: a new class of SVT algorithms based on RSVD}\label{sec_RSVT}
 In this section, we investigate, both numerically and theoretically, the replacement of the standard SVD with its randomized version in the computation of the soft-tresholding operator within the SVT algorithm, yielding the so-called RSVT algorithm. 
 We start by recalling RSVD in section~\ref{sec_RSVD} and in section~\ref{Basic RSVT} we illustrate its most straightforward use within SVT. Even though the adoption of basic (i.e., with no power iteration) RSVD may look computationally attractive, the lack of any power iterations often leads to too poor RSVD approximations jeopardizing the convergence of the overall RSVT scheme. This is showcased by providing a numerical experiment. In section~\ref{RSVT with power iterations} we show, both theoretically and numerically, that introducing power iterations in RSVD is beneficial to retrieve the convergence of SVT. Unfortunately, this significantly increases the computational cost as well, making RSVT with power iterations not competitive in practice. The last RSVT variant we propose is derived in section~\ref{sec:RSVT_Recycling}. This fully capitalizes on the computational efforts carried out at the $k$-th SVT iteration by performing subspace recycling. Theoretical results and numerical experiments show that this RSVT implementation is able to maintain the low computational cost per iteration of basic RSVT while achieving accuracy records similar to those attained by the deterministic SVT.

\subsection{The  Randomized Singular Value Decomposition}\label{sec_RSVD}
In this section we review the \textit{Randomized Singular Value Decomposition} (RSVD), a technique from randomized linear algebra introduced in \cite{rokhlin2010randomized} and further developed in the work by Halko et al. \cite{halko2011finding}. 
    The core idea of RSVD is to compute an approximate SVD of a large matrix $Y \in \mathbb{R}^{n_1 \times n_2}$ by projecting it onto a lower-dimensional subspace.
    The procedure can be summarized as follows.
  First, the projection step is obtained by drawing a sketching matrix $\Pi \in \mathbb{R}^{n_2 \times p}$ and then calculating a matrix $Q \in \mathbb{R}^{n_1 \times p}$ whose columns form an orthonormal basis for the range of $Z=Y\Pi$. 
 This can be done by simply computing the skinny QR factorization of $Z$.
   Having $Q$ at hand, one computes the standard SVD of the reduced matrix $Q^TY$, namely $Q^TY=W\Sigma V^T$.
   The SVD-like approximation given by RSVD is thus of the form $Y\approx (QW)\Sigma V^T$.
  
    Despite its easy implementation, RSVD has proven itself to be a very effective method and is nowadays one of the most well-established techniques in randomized numerical linear algebra. Accuracy, robustness, and computational cost of RSVD depend on a couple of factors.
\begin{itemize}
\item \textbf{Nature of $\Pi$}. The selection of the randomized matrix $\Pi$ is one of the crucial ingredients of RSVD. The most common alternatives are Gaussian matrices and Randomized Subsampled Trigonometric Transformations (RSTTs). While the use of the former class of matrices leads to more solid error bounds for RSVD, it also increases the cost of performing the matrix-matrix product $Y\Pi$. On the other hand, this operation is very cheap for $\Pi$ being a RSTT but only weaker theoretical guarantees can be obtained in this case. In this work, we always assume $\Pi$ to be a Gaussian matrix. Indeed, leveraging the sparsity of $Y$ in our context\footnote{$Y$ will amount to the iterate $Y^k$ of SVT.}, the computational cost of $Y\Pi$ is already very small. Moreover, the RSVD bounds for $\Pi$ Gaussian available in the literature will be of great aid in the derivation of the SVT convergence results proposed in this paper.  
    \item \textbf{Oversampling}. The use of an oversampling parameter $\ell$ (where we sample $p+\ell$ directions instead of $p$) ensures that the dominant singular vectors are captured even when the singular values decay slowly or are not well-separated. In practice, for $\Pi$ Gaussian, small values such as $\ell=5$ or $\ell=10$ often suffice to achieve performing approximation subspaces.
    \item \textbf{Power Iterations}. When the singular values of $Y$ decay slowly, the quality of $\text{range}(Q)$ can be enhanced by applying the sketching $\Pi$ to the matrix $B = (YY^T)^q Y$ for a small integer $q$. This transformation preserves the singular vectors, but accelerates the decay of the singular values: $\sigma_j(B) = \sigma_j(Y)^{2q+1}$. In principle, the matrix $Q$ can be computed as the orthogonal factor of the skinny QR factorization of $Z=B\Pi$. However, in \cite{halko2011finding} the use of an alternative implementation is recommended to improve numerical stability.  In particular, this strategy involves orthonormalizing the columns of the sampling matrix after each application of $Y$ and $Y^T$. 
\end{itemize}
\vspace{0.3cm}
\noindent
For an easier reference, the RSVD algorithm with power iterations is recalled in Algorithm~\ref{alg:rsvd}. 

\begin{algorithm}[t!]
    \caption{RSVD with power iterations}
    \label{alg:rsvd}
    \begin{algorithmic}[1]
        \Require Matrix $Y \in \mathbb{R}^{n_1 \times n_2}$, sketching matrix $\Pi \in \mathbb{R}^{n_2 \times (p+\ell)}$, no. power iterations $q\ge 0$.
        \Ensure Approximate SVD: $U, \Sigma, V$ such that $Y \approx U\Sigma V^T$.
%        \State Generate a Gaussian random matrix $\Pi \in \mathbb{R}^{n_2 \times (p+\ell)}$
        \State Compute $Z_0=Y\Pi$
        \State Compute skinny QR factorization ${Z}_0 = {Q}_0{R}_0$ 
        \For{$j = 1, 2, \dots, q$}
        \State Form $\bar{Z}_j = Y^T Q_{j-1}$
        \State Compute skinny QR factorization $\bar{Z}_j = \bar{Q}_j \bar{R}_j$ 
        
        \State Form $Z_j = Y\bar{Q}_j$
        \State Compute skinny QR factorization $Z_j = Q_j R_j$ 
    \EndFor
    
    \State Set $Q = Q_q$ 
        %\State Form the smaller matrix $B = Q^T Y$
        \State Compute the SVD of $Q^T Y$: $W \Sigma V^T = Q^T Y$
        \State Set $U = QW$
        \State \textbf{return} $U,\Sigma, V$
    \end{algorithmic}
\end{algorithm}

\subsection{Basic RSVT}\label{Basic RSVT}
The first approach we investigate consists in the naive integration of the RSVD technique, without power iterations ($q=0$), into the SVT framework. This approach has been already adopted to accelerate the soft-thresholding step within SVT, see \cite{oh2015fast}, but no theoretical analysis is available for the overall scheme.
The resulting algorithm, named basic RSVT, consists in computing an approximation to $\mathcal S_\tau(Y^{k-1})$ by RSVD. In particular, 
we approximate $\mathcal S_\tau(Y^{k-1})$ by $U\mathcal S_\tau(\Sigma)V^T$ where $U$, $\Sigma$, and $V$ are the outputs of Algorithm~\ref{alg:rsvd} with a $n_2\times(p+\ell)$ Gaussian sketching $\Pi$ and $q=0$.

In the following example we show that the lack of any power iteration within basic RSVD may make the latter fall short of producing a sequence of errors bounded in expected value. This drawback may prevent basic RSVT from converging, as shown next.

\begin{example}\label{EX1}{\rm
        The target matrix $A \in \mathbb{R}^{8000 \times 1000}$ with rank $r = 40$ is generated by setting $A = A_L A_R$, where the factors $A_L \in \mathbb{R}^{8000 \times 40}$ and $A_R \in \mathbb{R}^{40 \times 1000}$ are sampled independently with i.i.d. standard Gaussian entries, as suggested in \cite{CandesRecht2009}. The subset of observed indices $\Omega$ is selected via uniform random sampling without replacement, ensuring that $\mathcal{P}_\Omega(A)$ retains exactly $50\%$ of the total entries of $A$. We apply standard SVT and basic RSVT by setting $\tau=1500$, $\delta_k=1.99$ constant for all the iterations, $k_{max}=150$, and tolerance $tol$ equal to $10^{-6}$. Table~\ref{tab:BasicRSVTvsSVT} reports the number of iterations performed by the two algorithms, their running time, the rank of the computed solution $X^{opt}$, and 
    the following relative error $ E_A = \frac{\|A-X^{opt}\|_F}{\|X^{opt}\|_F}.
$

\begin{table}
\centering
\small
\begin{tabular}{ccccc}
%\hline
\textbf{Solver} & $k$ & $E_A$ & \textbf{Time} (s) & \textbf{Recovered rank}\\
\hline
    SVT &26 & 1.44e-06 & 20 & 40 \\
Basic RSVT &150 & 1.23e+00 & 15 & 93 \\
 %   \hline
\end{tabular}
\caption{Example~\ref{EX1}. Reconstruction of a rank-40 matrix $A$ supposing to know $50\%$ of its entries. }\label{tab:BasicRSVTvsSVT}
\end{table}

From these results is clear that basic RSVT is not a reliable, solid solver. Indeed, it fails to reach the required tolerance, with the error remaining in the order of units. Moreover, basic RSVT returns an approximate solution with a large rank compared to that of the original $A$. The only advantage of basic RSVT is its cheap computational cost. Indeed, even if this method performed $5\times$ iterations than SVT, its overall running time turned out to be smaller than that required by running 30 iterations of SVT. This means that the per-iteration cost of basic RSVT is rather moderate.
We would like to maintain such an appealing computational feature while  ensuring that the iterates converge to a neighborhood of the solution determined by the error in the SVD approximation.
 This will be the goal of the coming sections.
}
\end{example}

\subsection{RSVT with power iterations}\label{RSVT with power iterations}
The second RSVT approach involves the use of the RSVD technique with power iterations. 
Increasing the number of power iterations, as shown in Theorem \ref{theorem_RSVT_PI_convergence} below, significantly improves the output error thus meeting the assumptions in Theorem~\ref{th_conv_st}, with a suitable choice of the algorithmic parameters. However, performing a large number of power iterations remarkably increases the overall computational cost as well; see, e.g., Example~\ref{EX2}. We report this new approach in Algorithm~\ref{alg:RSVTPI}.

\begin{algorithm}[t!]
\caption{RSVT with Power Iterations}\label{alg:RSVTPI}
\begin{algorithmic}
\Require Sample set $\Omega$, observed entries $P_\Omega(A)$, a sequence of step sizes $\{\delta_k\}$, threshold parameter $\tau$, tolerance $tol$, max. iteration count $k_{max}$, initial guess $Y^0$, number of power iterations $q\ge 0$, initial oversampling parameter $\ell\ge 0$, initial rank $p_0$
        \Ensure $X^{opt}$
        \For {$k = 1, 2, \dots, k_{max}$}
        \State Set $\ell_k=\ell$
            \Repeat
                \State Generate a Gaussian random matrix $\Pi \in \mathbb{R}^{n_2 \times (p_{k-1}+\ell_k)}$
                \State Compute $U^{k-1}$, $\Sigma^{k-1}$, $V^{k-1}$ by Algorithm~\ref{alg:rsvd} applied to $Y^{k-1}$ with sketching $\Pi$ and $q$ power its.
                         
\State Increase $\ell_k$
            \Until $\sigma_{p_{k-1}+\ell_k}(\Sigma^{k-1}) \le \tau$
            \State Set $p_k := \max\{j : \sigma_j\left(\mathcal S_\tau(\Sigma^{k-1})\right) > 0\}$
            \State Set $X^k := U^{k-1}(:,1:p_k)\mathcal S_\tau(\Sigma^{k-1})(1:p_k,1:p_k)(V^{k-1}(:,1:p_k))^T$
            \If {$||\mathcal P_\Omega(X^k) - \mathcal P_\Omega(A)||_F / ||\mathcal P_\Omega(A)||_F < tol$} 
                \State \textbf{break}
            \EndIf
            \State \textbf{Update} $Y^k = Y^{k-1} + \delta_k \left(\mathcal P_\Omega(A) - \mathcal P_\Omega(X^k)\right)$
        \EndFor
        \State \textbf{return} $X^{opt} = X^k$
\end{algorithmic}
\end{algorithm}

\begin{remark}\label{rem:oversampling_adaptive}
    From a computational point of view, Algorithm \ref{alg:RSVTPI} adopts an adaptive strategy for the oversampling parameter and consequently for the target rank. At iteration $k$, the target rank is initialized as $p_k = p_{k-1} + \ell_k$, where $\ell_k$ is the initial, user-defined, oversampling parameter. We then compute the RSVD with target rank $p_k$ and the current oversampling parameter, until a singular value smaller than or equal to $\tau$ is detected. If all computed singular values exceed $\tau$, we increment the oversampling parameter by 5 (i.e. $\ell_k=\ell_k+5$) to capture additional information. Finally $p_k$ is set equal to the number of singular value greater than $\tau$.
    This is in line with the rank-adaptive strategy originally introduced in \cite[Algorithm 1]{cai2010singular} for an iterative, yet deterministic, approximation of $\mathcal{S}_\tau(Y^{k-1})$.
    \end{remark}

Before presenting the main theoretical results on the convergence of RSVT with power iterations, it is necessary to establish an estimate for the expected error incurred by the RSVD method, in particular with the power iterations technique. This is done in the next lemma coming from~\cite[Theorem 3]{ZhangetAL2018}.

\begin{lemma}{{\cite[Theorem 3]{ZhangetAL2018}}}\label{theorem_power_iterations}
Let $Y\in\mathbb{R}^{n_1\times n_2}$ have singular values $\sigma_1(Y)\ge\sigma_2(Y)\ge\cdots\ge\sigma_{\min(n_1,n_2)}(Y)$. Choose a target rank $p\ge2$ and an oversampling parameter $\ell\ge2$ with $p+\ell\le\min(n_1,n_2)$, and assume $\operatorname{rank}(Y)\ge p$. Draw a standard Gaussian matrix $\Pi\in\mathbb{R}^{n_2\times(p+\ell)}$, let $B=(YY^T)^qY$ for an integer $q\ge0$, and let $Q$ be the orthogonal factor of the skinny QR factorization of $Z=B\Pi$. Then
\begin{equation}\label{bound_PI}
\mathbb{E}\big[\|Y-QQ^TY\|_F^2\big]\le\bigg(1+\Big(\frac{\sigma_{p+1}(Y)}{\sigma_p(Y)}\Big)^{4q}\frac{p}{\ell-1}\bigg)\bigg(\sum_{i>p}\sigma_i(Y)^{2}\bigg).
\end{equation}
\end{lemma}
With the bound of Lemma \ref{theorem_power_iterations}, we can estimate the expected value of the Frobenius norm of the error introduced by the RSVD technique. 
In particular, we consider, at each iteration $k$, the error defined as follows
\begin{equation}\label{chi_def}
\mathbb{X}^k := \mathcal S_\tau(Q^k(Q^k)^T \widetilde{Y}^{k-1}) - \mathcal S_\tau(\widetilde{Y}^{k-1}),
\end{equation}
where $Q^k$ is the orthogonal matrix computed by applying RSVD with power iterations, namely $Q^k$ is the orthogonal factor of the skinny QR factorization of $Z^k=(\widetilde{Y}^{k-1}(\widetilde{Y}^{k-1})^T)^q\widetilde{Y}^{k-1}\Pi$.
The quantity in~\eqref{chi_def} represents the error incurred by calculating $\mathcal S_\tau(\widetilde{Y}^{k-1})$ in Algorithm~\ref{alg:RSVTPI} at each iteration $k$. Specifically, for each $k$, the soft-thresholding operator is applied not to the exact matrix $\widetilde{Y}^{k-1}$, but to its approximation $Q^k(Q^k)^T\widetilde{Y}^{k-1}$ generated via the RSVD.

To prove the following theorem, which provides an upper bound for the expected value of the Frobenius norm of the error $\mathbb{X}^k$, we make two assumptions at each iteration $k$: first, the RSVD is computed with the target rank $p_{k-1}$ obtained from the previous iteration; second, the initial oversampling parameter $\ell$ is sufficiently large to guarantee that at least one singular value computed via RSVD is greater than $\tau$.

\begin{theorem}\label{theorem_RSVT_bound}
Let $\{\widetilde{X}^k,\widetilde{Y}^k\}$ be as in \eqref{Sequences_SVT_st}, generated by RSVT (Algorithm \ref{alg:RSVTPI}). Assume that $\{\widetilde{Y}^k\}$ satisfies the assumptions of Lemma \ref{theorem_power_iterations} for each $k>0$, and recall that at each iteration $k$ the RSVD step uses $q\ge0$ power iterations, an oversampling parameter $\ell\ge2$ and a target rank $p_{k-1}\ge2$, computed at the previous iteration, with $\operatorname{rank}(\widetilde{Y}^{k-1})\ge p_{k-1}$. Let the perturbation error be defined as in \eqref{chi_def}. Then,
\begin{align}
\mathbb{E}\left [\|\mathbb{X}^k\|_F^2\right ]&\le\mathbb{E}\bigg[\Big(\frac{\sigma_{p_{k-1}+1}(\widetilde{Y}^{k-1})}{\sigma_{p_{k-1}}(\widetilde{Y}^{k-1})}\Big)^{4q}\frac{p_{k-1}}{\ell-1}\sum_{i>p_{k-1}}\sigma_i(\widetilde{Y}^{k-1})^{2}\bigg]\nonumber\\
&\quad+\mathbb{E}\bigg[\sum_{i=p_{k-1}+1}^{p_{k-1}+\ell}\sigma_i(\widetilde{Y}^{k-1})^{2}+\sum_{i>p_{k-1}+\ell}\max\big(\sigma_i(\widetilde{Y}^{k-1})^2-\tau^2,0\big)\bigg]\label{eq:RSVT_bound}.
\end{align}
\end{theorem}
\begin{proof}
    Considering the definition of $\mathbb{X}^k$, the definition of $\mathcal{P}_\tau$, given in~\cite[Definition 5.1]{nostroDet}, %\ref{Operator_shrinkage_bis} 
    and~\cite[Lemma 5.3]{nostroDet}, we can estimate, for any realization 
    \begin{align*}
    \|\mathbb{X}^k\|_F^2&=\|\mathcal S_\tau(Q^k(Q^k)^T\widetilde{Y}^{k-1}) - \mathcal S_\tau(\widetilde{Y}^{k-1})\|_F^2\\
    &\leq \|(I-Q^k(Q^k)^T) \widetilde{Y}^{k-1}\|_F^2-\|\mathcal P_\tau\left(Q^k(Q^k)^T \widetilde{Y}^{k-1}\right)-\mathcal P_\tau(\widetilde{Y}^{k-1})\|_F^2\\
    &=\|(I-Q^k(Q^k)^T) \widetilde{Y}^{k-1}\|_F^2-\sum_{i>p_{k-1}+\ell}\min\left(   \sigma_i(\widetilde{Y}^{k-1}),\tau\right)^2.
    \end{align*}
    For the last inequality we use~\cite[Lemma 5.4]{nostroDet} because $Q^k(Q^k)^T$ is an orthonormal projector and $Q^k(Q^k)^T\widetilde{Y}^{k-1}$ has rank $p_{k-1}+\ell$.
    
    Taking the conditional expected value on both sides, 
    taking into account that $p_{k-1}$ is known at iteration $k$ and using Lemma \ref{theorem_power_iterations} with target rank $p_{k-1}$ and oversampling $\ell$, we obtain
\begin{align*}
        \mathbb{E}_{k-1}\left[\|\mathbb{X}^k\|_F^2\right]&\leq \mathbb{E}_{k-1}\left[\|(I-Q^k(Q^k)^T) \widetilde{Y}^{k-1}\|_F^2\right]-\sum_{i>p_{k-1}+\ell}\min\left(\sigma_i(\widetilde{Y}^{k-1}),\tau\right)^2\\
        &\leq\bigg(\bigg(\frac{\sigma_{p_{k-1}+1}(\widetilde{Y}^{k-1})}{\sigma_{p_{k-1}}(\widetilde{Y}^{k-1})}\bigg)^{4q}\frac{p_{k-1}}{\ell-1}\bigg)\bigg(\sum_{i> p_{k-1}} \left(\sigma_i(\widetilde{Y}^{k-1})\right)^{2}\bigg)\\
    &\quad+\sum_{i> p_{k-1}} \left(\sigma_i(\widetilde{Y}^{k-1})\right)^{2}-\sum_{i>p_{k-1}+\ell}\min\left(\sigma_i(\widetilde{Y}^{k-1}),\tau\right)^2,
    \end{align*}
where  $\mathbb{E}_{k-1}\big[\cdot\big]$ denotes the conditional expectation  given all the information available up to step $k-1$.
Finally, taking the total expectation on both sides and using the tower property, straightforward
calculations yield the bound~\eqref{eq:RSVT_bound}.
\end{proof}

\begin{remark}\label{Remark_theory_ell}
    In Theorem \ref{theorem_RSVT_bound} we assumed a fixed and sufficiently large oversampling parameter. A similar result can be proved assuming to use  the adaptive strategy outlined in Remark~\ref{rem:oversampling_adaptive}. Specifically, we should introduce unsuccessful 
    iterations; i.e.  each time that with the current value of $\ell_k$, all the computed singular values are larger than $\tau$ we label that iteration as unsuccessful, update $k$, take $\ell_{k+1}>\ell_k$ and   
    re-executed RSVD  using a freshly drawn Gaussian matrix $\Pi$. In this way, all algorithmic parameters become known at the current iteration and statistically independent of $\Pi$, thereby preserving the validity of the theoretical bounds.
\end{remark}

Inequality \eqref{eq:RSVT_bound} shows that in case of RSVT with $q = 0$ the mean error of the sequence generated by the algorithm remains consistently larger than in the case where $q > 0$, reaching its minimum in the lim
it as $q \to +\infty$. In the following result we analyze the asymptotic behaviour of the expected error  $E[\|\widetilde X^T-X^*\|_F^2]$ whenever $q$ grows logarithmically with $k$.

\begin{theorem}\label{theorem_RSVT_PI_convergence}
Let $\{\widetilde{X}^k,\widetilde{Y}^k\}$ be as in \eqref{Sequences_SVT_st}, generated by RSVT with power iterations (Algorithm \ref{alg:RSVTPI}). Under the assumptions of Theorem \ref{theorem_RSVT_bound}, assume that $\mathbb{E}\left [\|\widetilde{Y}^{k}\|_2\right ]$ is finite, that $\frac{\sigma_{p_{k-1}+1}(\widetilde{Y}^{k-1})}{\sigma_{p_{k-1}}(\widetilde{Y}^{k-1})}\le\epsilon< 1$ for each realization of $\widetilde{Y}^{k}$, $k>0$, and that the RSVD at iteration $k$ uses an oversampling parameter $\ell\ge2$ and 
$q_k>0$ power iterations, where, given two positive constants $c$ and $z$,  the sequence
$\{q_k\}$ satisfies 
$
q_k \ge \Big \lceil \frac{(1+z)\ln(k) - \ln(c)}{4\ln(1/\epsilon)}\Big \rceil.
$
 For $k\ge 1$, let
\begin{equation*}
E_k\coloneq\mathbb{E}\Big[\sum_{i>p_{k-1}+\ell}\max\big(0,\sigma_i(\widetilde Y^{k-1})^2-\tau^2\big)\Big]+\mathbb{E}\Big[\sum_{i=p_{k-1}+1}^{p_{k-1}+\ell}\sigma_i(\widetilde Y^{k-1})^2\Big],  
\end{equation*}
and assume $\sum_{k=1}^\infty E_k\coloneq  \widetilde E_1<+\infty$. Then there exists a constant $E>0$, independent of $T$, such that
$
    \lim_{T\to\infty}\mathbb E\left[\|\widetilde X^T-X^*\|_F^2\right ]\leq2E.$
    \end{theorem}
\begin{proof}
Using inequality \eqref{eq:RSVT_bound}, we observed that
\begin{align*}
\sum_{k=1}^\infty \mathbb{E}[\|\mathbb{X}^k\|_F^2]&\leq \sum_{k=1}^\infty \mathbb{E}\bigg[\Big(\frac{\sigma_{p_{k-1}+1}(\widetilde{Y}^{k-1})}{\sigma_{p_{k-1}}(\widetilde{Y}^{k-1})}\Big)^{4q_k}\frac{p_{k-1}}{\ell-1}\sum_{i>p_{k-1}}\sigma_i(\widetilde{Y}^{k-1})^{2}\bigg]+\widetilde E_1\\
&\leq\sum_{k=1}^\infty\bigg(\epsilon^{4q_k}\frac{\min(n_1,n_2)}{\ell-1}\bigg)\mathbb{E}\left[\sum_{i> p_{k-1}} \left(\sigma_i(\widetilde{Y}^{k-1})\right)^{2}\right]+\widetilde E_1\\
&\leq \sum_{k=1}^\infty\bigg(\frac {c}{k^{1+z}}\frac{\min(n_1,n_2)}{\ell-1}\bigg)\mathbb{E}\left[\sum_{i> p_{k-1}} \left(\sigma_i(\widetilde{Y}^{k-1})\right)^{2}\right]+\widetilde E_1,
\end{align*}
where the last equality comes from the definition of $q_k$.

Since $\mathbb{E}\left[\sum_{i> p_{k-1}} \left(\sigma_i(\widetilde{Y}^{k-1})\right)^{2}\right]$ is finite by assumption, $\sum_{k=1}^\infty \mathbb{E}[\|\mathbb{X}^k\|_F^2]$ is finite as well. We define 
\begin{equation*}
    \sum_{k=1}^\infty\bigg(\frac {c}{k^{1+z}}\frac{\min(n_1,n_2)}{\ell-1}\bigg)\mathbb{E}\left[\sum_{i> p_{k-1}} \left(\sigma_i(\widetilde{Y}^{k-1})\right)^{2}\right]\coloneq \widetilde E_2,
\end{equation*} 
and apply the Corollary~\ref{Corr_stochasticerror} to the
sequence \eqref{Sequences_SVT_st} that yields
\begin{equation*}
    \lim_{T\to\infty}\mathbb E\left[\|\widetilde X^T-X^*\|_F^2\right]\leq2\left(\widetilde E_1+\widetilde E_2 \right)\coloneq 2E <+\infty,
\end{equation*}
which proves the claimed bound.
\end{proof}
This theorem shows that, when the number of power iterations increases logarithmically with the iteration index the contribution
of the power iterations term in the expected value of the perturbation $\mathbb X^k$ is summable. The
perturbation $\mathbb E\left[\|\mathbb X^k\|_F^2\right]$ is then controlled by $E_k$, which depends on the $\ell$ singular values following the $p_{k-1}$-th one and on the post-shrinkage tail beyond $p_{k-1}+\ell$, plus a summable term that involves the number of power iterations. Consequently, the expected error remains bounded as $T\to\infty$, with a bound of order $2E$, where $E$ collects both contributions. If $\tau$ is larger than the singular values of $\widetilde Y^{k-1}$ beyond index $p_{k-1}+\ell$, the tail vanishes, leaving only the contribution of the $\ell$ singular values following the $p_{k-1}$-th one, together with the power-iteration term.

\begin{example}\label{EX2}
{\rm
    To evaluate this new approach, we consider the same experimental setup detailed in Experiment \ref{EX1}. %\tabcolsep5.7pt 
\begin{table}[t!]
    \centering
    \small
\begin{tabular}{ccccc}
%\hline
\textbf{Solver} & $k$ & $E_A$ & \textbf{Time} (s) & \textbf{Recovered rank}\\
\hline
SVT &26 & 1.44e-06 & 20 & 40 \\
Basic RSVT &150 & 1.23e+00 & 14.6 & 93 \\
RSVT w/ $q=3$ & 150 & 2.85e-03 & 22.2 & 40 \\
RSVT w/ $q=5$ &150 & 4.35e-05 & 29.4 & 40 \\
RSVT w/ $q=6$ & 26 & 1.44e-06 & 13.6 & 40 \\
    %\hline
    \end{tabular}
    \caption{Reconstruction of a rank-40 matrix with $50\%$ of known entries with the SVT and RSVT method with different number of power iterations. Same dataset as in Example~\ref{EX1}.} 
    \label{tab:RSVTqvsSVT}
\end{table}
The results shown in Table~\ref{tab:RSVTqvsSVT} are consistent with the theory presented in this section. First, as proved in Theorem~\ref{theorem_RSVT_PI_convergence}, increasing the number of power iterations reduces the error; however, it also significantly increases the computational cost per iteration. For instance, with lower values of $q$ (such as $q=3$), the error remains larger than that of standard SVT, while the computational time already increases. Furthermore, inequality~\eqref{eq:RSVT_bound} shows that the error with $q=0$ is strictly greater than those obtained with $q>0$, which perfectly aligns with our numerical findings, as shown in Figure \ref{fig:RSVTqvsSVT}. Interestingly, Table~\ref{tab:RSVTqvsSVT} highlights that setting $q=6$ yields a significantly lower total execution time compared to SVT. This improvement arises because the total number of required iterations drops substantially compared to $q=5$, matching that of SVT, while the execution time per individual iteration remains shorter for RSVT. Despite this localized improvement, the RSVT with power iterations approach generally becomes computationally prohibitive for large-scale matrix reconstruction, which motivates the development of the more efficient strategy introduced in the next section.

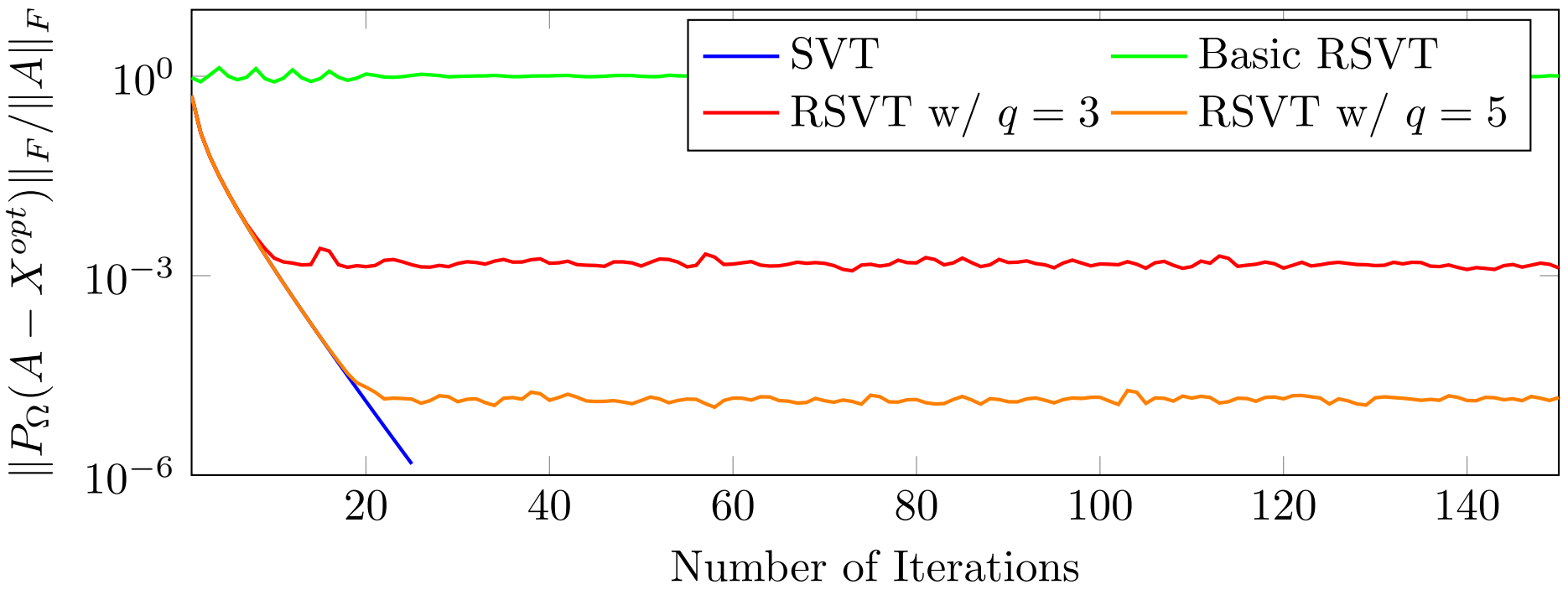
\begin{figure}[t!]
        \centering
        \begin{tikzpicture}
        \begin{axis}[ 
        legend columns=2,
           legend entries={SVT, Basic RSVT, RSVT w/ $q=3$, RSVT w/ $q=5$},
       %     legend to name=named1,
            legend style={text=black},
legend cell align=left,
xlabel = {Number of Iterations},
ylabel = {$\|P_\Omega(A-X^{opt})\|_F/\|A\|_F$},
       height = .25 \textheight,
              width = .95 \textwidth,
xmax = 150,
xmin = 1,
ymin = 1e-6, ymax = 1e1,
 ymode = log
]
\addplot[thick, mark=none, blue] table {data/dataRSVTqvsSVT_SVT};
\addplot[thick, mark=none, green] table {data/dataRSVTqvsSVT_RSVT0};
\addplot[thick, mark=none, red] table {data/dataRSVTqvsSVT_RSVT3};
\addplot[thick, mark=none, orange] table {data/dataRSVTqvsSVT_RSVT5};
\end{axis}
     \end{tikzpicture}
%\vspace{0.4cm}     
\begin{center}
%\pgfplotslegendfromname{named1}
\end{center}
           \caption{Relative error in the known entries during the calculation.}
     \label{fig:RSVTqvsSVT}
     \end{figure}

 }
\end{example}

\subsection{RSVT with recycling}\label{sec:RSVT_Recycling} 
In this section, we illustrate another way to exploit RSVD within SVT. We start from the following easy observation. By recalling the definition of the sequence $\widetilde{Y}^k$ in \eqref{Sequences_SVT_st}, we can notice that, for a converging SVT, the distance between $\widetilde Y^k$ and $\widetilde Y^{k-1}$ becomes smaller at each iteration. Indeed,
$ \|\widetilde Y^k-\widetilde Y^{k-1}\|=\delta_k\|\mathcal P_{\Omega}(A)-\mathcal P_{\Omega}(X^k)\|$
and when convergence takes place it means exactly that the sequence $\mathcal P_{\Omega}(X^k)$ converges to $\mathcal P_{\Omega}(A)$ as $k$ goes to infinity.
%as proved in Theorem \ref{thm:Conv_SVT}.
Hence, with $k$ large enough, $\widetilde Y^k$ is very close to $\widetilde Y^{k-1}$ and so their column subspaces. Therefore, reusing the subspace calculated at iteration $k$ 
 to compute an informative approximation space also for $\widetilde Y^k$ may be beneficial.
 Motivated by this observation,
 we recycle the right singular vectors of $\widetilde Y^{k-1}$ and adopt them as part of the sketching matrix used by RSVD; see Algorithm~\ref{alg:RSVT_recycling}. Clearly, at the first iteration, we have no right singular vectors to enhance the computation of $\mathcal{S}_\tau(Y^0)$ via RSVD and we thus start
with a Gaussian sketching matrix $\Pi$ with a sufficiently large number of columns. Notice that a similar recycling technique has been proposed in~\cite{feng2018faster}. However, in that paper the authors employ only the left singular vectors $V^{k-1}$ to sketch $\widetilde Y^{k-1}$, with no extra Gaussian vectors as we do. Moreover, no convergence analysis is provided in~\cite{feng2018faster}.

This easy, yet effective, idea has major impact on the performance of RSVD. Indeed, the numerical results in the next section shows that
a very limited number power iterations (possibly none) within RSVD is sufficient to retrieve the convergence behaviour of  standard SVT. This drastically reduces the computational cost of RSVT.

\begin{algorithm}[t!]
\caption{RSVT with recycling}\label{alg:RSVT_recycling}
\begin{algorithmic}[1]
\Require Sample set $\Omega$, observed entries $P_\Omega(A)$, a sequence of step sizes $\{\delta_k\}$, threshold parameter $\tau$, tolerance $tol$, threshold $\tau$, max. iteration count $k_{max}$, initial guess $Y^0$, number of power iterations $q$, oversampling parameter $\ell$, initial rank $p_0$ 
\Ensure $X^{opt}$
\For{$k=1, 2, \dots, k_{max}$}  
\State Set $\ell_k=\ell$
\Repeat
\If{$k=1$ or number of columns of $V^{k-2}$ is less than $p_{k-1}$}
\State Generate a $n_2\times (p_{k-1}+\ell_k)$ random matrix $\Pi$ \Comment{\textit{Refresh strategy}} \label{alg:refresh}
\Else
\State Generate a $n_2\times \ell_k$ random matrix $\Xi$
\State Build a new matrix $\Pi=[V^{k-2}(:,1:p_{k-1}),\Xi]$
\EndIf
\State Compute $U^{k-1}$, $\Sigma^{k-1}$, $V^{k-1}$ by Algorithm~\ref{alg:rsvd} applied to $Y^{k-1}$ with sketching $\Pi$ and $q$ power its.
\State Increase $\ell_k$
\Until $\sigma_{p_{k-1}+\ell_k}(\Sigma^{k-1})\leq \tau$
\State Set $p_k=\max\{j:\sigma_j(\Sigma^{k-1})> \tau\}$
\State Set $X^k := U^{k-1}(:,1:p_k)\mathcal{S}_\tau(\Sigma^{k-1}(1:p_k,1:p_k))(V^{k-1}(:,1:p_k))^T$

\If{$\|\mathcal P_\Omega(X^k)-\mathcal P_\Omega(A)\|_F/\|\mathcal P_\Omega(A)\|_F\leq tol$}
\State Break
\EndIf
\State $Y^k= Y^{k-1}+\delta_k \left(\mathcal P_\Omega(A)-\mathcal P_\Omega(X^k)\right)$
\EndFor
\end{algorithmic}
\end{algorithm}
\begin{remark}
    In the implementation of Algorithm~\ref{alg:RSVT_recycling}, we adopt the adaptive strategy outlined in Algorithm~\ref{alg:RSVTPI} and discussed in Remark~\ref{rem:oversampling_adaptive} to select the rank and the oversampling parameter. The theoretical analysis relies on the same assumption on $\ell$ made in Theorem~\ref{theorem_RSVT_PI_convergence}, as discussed in Remark~\ref{Remark_theory_ell}.
\end{remark}

Also with this approach, the calculated sequences are the same as \eqref{Sequences_SVT_st} where the error is introduced by the recycling technique. To understand the resulting error, it is necessary to retrace the logic of this technique. For the sake of simplicity, let the number of RSVD power iterations $q$ to be set to zero.
At each SVT iteration $k>0$, RSVD generates a Gaussian matrix $\Pi\in\mathbb{R}^{n_2\times \ell}$ and sketches $\widetilde{Y}^{k-1}$ as follows
{\small
\begin{align*}
\widetilde{Y}^{k-1} [V^{k-2}(:,1:p_{k-1}), \Pi]=&\:\bigg(\widetilde{Y}^{k-2}-\delta_k\bigg(\mathcal{P}_\Omega(A)-\mathcal{P}_\Omega(X^{k-1})\bigg)\bigg) [V^{k-2}(:,1:p_{k-1}), \Pi]\\
=&\;[U^{k-2}(:,1:p_{k-1})\Sigma_{k-2}(1:p_{k-1},1:p_{k-1}),\widetilde{Y}^{k-2}\Pi]\\
&\;-\delta_k\bigg(\mathcal{P}_\Omega(A)-\mathcal{P}_\Omega(X^{k-1})\bigg) [V^{k-2}(:,1:p_{k-1}), \Pi] .
\end{align*}
}
Then, a skinny QR factorization of the right-hand side above is compute; let $\widetilde{Q}_k$ denote the Q factor of this QR factorization. While we cannot fully characterize $\text{range}(\widetilde{Q}_k)$, we can certainly say that 
 $\operatorname{range}(U^{k-2}(:,1:p_{k-1}))\subseteq\text{range}(\widetilde{Q}_k)$. Therefore, we can write
\begin{equation}\label{Q_rec}
\widetilde{Q}_k = \bigl[\, U^{k-2}(:,1:p_{k-1}), \Xi \,\bigr],
\end{equation}
for some $\Xi$ having orthonormal columns that are orthogonal to 
$U^{k-2}(:,1:p_{k-1})$. The matrix $\Xi$ represents any new direction introduced through the terms $\widetilde{Y}^{k-2}\Pi$ and
$(\mathcal{P}_\Omega(A)-\mathcal{P}_\Omega(X^{k-1})) [V^{k-2}(:,1:p_{k-1}), \Pi]$ and it may be empty if $ \operatorname{range}(\widetilde{Y}^{k-1} [V^{k-2}(:,1:p_{k-1}), \Pi])
\subseteq \operatorname{range}(U^{k-2}(:,1:p_{k-1}))$,
that is, if no new information is generated outside the previously computed left singular subspace.
After the computation of $\widetilde{Q}_k$, the method consists in applying the thresholding operator to the matrix $\widetilde{Q}_k\widetilde{Q}_k^T\widetilde{Y}^{k-1}$.

Hence,
\begin{equation}\label{chi_def_R}
    \mathbb{X}^k = \mathcal S_\tau(\widetilde{Q}_k\widetilde{Q}_k^T \widetilde{Y}^{k-1}) - \mathcal S_\tau(\widetilde{Y}^{k-1}),
\end{equation}
with $\widetilde{Q}_k$ given in \eqref{Q_rec}.
This method thus produces a stochastic process with random variables $\{\Pi^k,\widetilde{Y}^k,\widetilde{X}^k,\widetilde{Q}_k,\mathbb{X}^k,p_k\}$ and we can consider the $\sigma$-algebra defined by $\mathcal{F}_k=\sigma\left(\Pi^1, \Pi^2, \dots,\Pi^k\right).$

\begin{theorem}\label{theorem_bound_recycling}
Let $\{\widetilde{X}^k,\widetilde{Y}^k\}$ be as in \eqref{Sequences_SVT_st}, generated by RSVT with recycling (Algorithm~\ref{alg:RSVT_recycling}), and let the perturbation error be defined as in \eqref{chi_def_R}. Then, for any realization and any $k\ge2$,
{\small
\begin{equation}\label{RSVT_error_bound}
\|\mathbb{X}^k\|_F^2\le\sum_{i=p_{k-1}+1}^{\min(n_1,n_2)}\sigma_i(\widetilde{Y}^{k-2})^2-\sum_{i=p_{k-1}+\ell+1}^{\min(n_1,n_2)}\min\big(\sigma_i(\widetilde{Y}^{k-1}),\tau\big)^2+\delta_{k-1}^2\|X^*-\widetilde X^{k-1}\|_F^2.
\end{equation}}
\end{theorem}
\begin{proof}
Let $\widetilde{R}^{k}:=\delta_k\bigg(\mathcal{P}_\Omega(A)-\mathcal{P}_\Omega(\widetilde X^k)\bigg)$, so that $\widetilde{Y}^{k}=\widetilde{Y}^{k-1}+\widetilde{R}^{k}$. Recalling the definition of $\widetilde{Q}^k$  in \eqref{Q_rec}, it holds
{\small
\begin{align*}
\|S_\tau(\widetilde{Q}_{k}\widetilde{Q}_{k}^T\widetilde{Y}^{k-1})-S_\tau(\widetilde{Y}^{k-1})\|_F^2\leq&\; \|(\widetilde{Q}_{k}\widetilde{Q}_{k}^T-I)\widetilde{Y}^{k-1}\|_F^2-\|\mathcal P_\tau(\widetilde{Q}_{k}\widetilde{Q}_{k}^T\widetilde{Y}^{k-1})-\mathcal P_\tau(\widetilde{Y}^{k-1})\|_F^2\\
%& \;\\
\leq&\; \|(\widetilde{Q}_{k}\widetilde{Q}_{k}^T-I)\widetilde{Y}^{k-2}\|_F^2+\|(\widetilde{Q}_{k}\widetilde{Q}_{k}^T-I)\widetilde{R}^{k-1}\|_F^2\\
&\;-\sum_{i=p_{k-1}+\ell+1}^{\min(n_1,n_2)}\min(\sigma_i(\widetilde{Y}^{k-1}),\tau)^2,
\end{align*}
}
where $\mathcal P_\tau$ is defined in~\cite[Definition 5.1]{nostroDet}. For the last inequality we use ~\cite[Lemma 5.4]{nostroDet} because $\widetilde{Q}_k\widetilde{Q}_k^T$ is an orthonormal projector and $\widetilde{Q}_{k}\widetilde{Q}_{k}^T\widetilde{Y}^{k-2}$ has rank $p_{k-1}+\ell$.

We focus on the first term of the right-hand side in the last inequality. For any realization, we have 
\begin{equation*}
\widetilde{Q}_{k}\widetilde{Q}_{k}^T\widetilde{Y}^{k-2}=U^{k-2}(:,1:p_{k-1})(U^{k-2}(:,1:p_{k-1}))^T \widetilde{Y}^{k-2}+\Xi\Xi^T\widetilde{Y}^{k-2}.
\end{equation*}
Notice the role of $\Xi$: if $\text{Range}(\Xi)\subseteq\text{Range}(U^{k-2}(:,1:p_{k-1}))$, the new directions do not add any new information about $\widetilde{Y}^{k-2}$, then $\widetilde{Q}_{k}\widetilde{Q}_{k}^T\widetilde{Y}^{k-2}$ amounts to the truncated SVD of $\widetilde{Y}^{k-2}$ of rank $p_{k-1}$ and thus $\|\widetilde{Q}_{k}\widetilde{Q}_{k}^T\widetilde{Y}^{k-2}-\widetilde{Y}^{k-2}\|_F^2=\sum_{i=p_{k-1}+1}^{\min(n_1,n_2)}\sigma_i(\widetilde{Y}^{k-2})^2$. 
If $\operatorname{Range}(\Xi)$ is not contained in $\operatorname{Range}(U^{k-2}(:,1:p_{k-1}))$, then, there exists a full rank matrix $L\in\mathbb{R}^{(n-p_{k-1})\times \ell}$ such that $\Xi=U^{k-2}(:,p_{k-1}+1:n)L$. Notice, moreover, that $L$ has orthogonal columns in agreement with the orthogonality of $\Xi$. Indeed, 
\begin{equation*}
I=\Xi^T\Xi=(U^{k-2}(:,p_{k-1}+1:n)L)^TU^{k-2}(:,p_{k-1}+1:n)L=L^TL.
\end{equation*}
We now write
\begin{align*}
\widetilde{Q}_{k}\widetilde{Q}_{k}^T\widetilde{Y}^{k-2}&=U^{k-2}(:,1:p_{k-1})(U^{k-2}(:,1:p_{k-1}))^T \widetilde{Y}^{k-2}+\Xi\Xi^T\widetilde{Y}^{k-2}\\
&=U_{k-2} \begin{bmatrix}
\Sigma^{k-2}(:,1:p_{k-1})&\\
& LL^T \Sigma^{k-2}(:,p_{k-1}+1:n)\\
\end{bmatrix}
(V^{k-2})^T,
\end{align*}
Therefore, we have 
{\small
\begin{align}\label{Stau_bound2}
\|\widetilde{Q}_{k}\widetilde{Q}_{k}^T\widetilde{Y}^{k-2}-\widetilde{Y}^{k-2}\|_F^2=&\,\left\|U^{k-2}\left(
\begin{bmatrix}
0&\\
& (LL^T-I) \Sigma^{k-2}(:,p_{k-1}+1:n)\\
\end{bmatrix}\right)(V^{k-2})^T\right\|_F^2\notag \\
=&\left\|(LL^T-I)
     \Sigma^{k-2}(:,p_{k-1}+1:n)  \right\|_F^2\notag
\leq \|\Sigma^{k-2}(:,p_{k-1}+1:n)\|_F^2.
\end{align}
}
We now turn our attention to the term $\|\widetilde{Q}_{k}\widetilde{Q}_{k}^T\widetilde{R}^{k-1}-\widetilde{R}^{k-1}\|_F^2$. For any realization, it holds 
\begin{align*}
    \|\widetilde{Q}_{k}\widetilde{Q}_{k}^T\widetilde{R}^{k-1}-\widetilde{R}^{k-1}\|_F^2\leq &\;\|\widetilde{R}^{k-1}\|_F^2=\delta_{k-1}^2\|\mathcal{P}_\Omega(A)-\mathcal{P}_\Omega(\widetilde{X}^{k-1})\|_F^2\\
    =& \;\delta_{k-1}^2\|\mathcal{P}_\Omega(X^*)-\mathcal{P}_\Omega(\widetilde{X}^{k-1})\|_F^2\leq\delta_{k-1}^2\|X^*-\widetilde{X}^{k-1}\|_F^2,
    \end{align*}

where we used that $\mathcal{P}_\Omega(A)=\mathcal{P}_\Omega(X^*)$, and the thesis follows.
\end{proof}

We conclude the analysis merging the general result of Theorem \ref{th_conv_st} of section \ref{sec:Stochastic_convergence_analysis} with the results of Theorem \ref{theorem_bound_recycling}, specialized for RSVT with recycling.

\begin{theorem}\label{th:rsvtr_conv}
Let $\{\widetilde{X}^k,\widetilde{Y}^k\}$ be as in \eqref{Sequences_SVT_st}, generated by RSVT with recycling (Algorithm \ref{alg:RSVT_recycling}), and let the error $\mathbb X^k$ be defined as in \eqref{chi_def_R}. Suppose that $\{\delta_k\}$ satisfies \eqref{eq:deltak_condition}, $\sum_{k=1}^\infty\delta_k=+\infty$ and $D:=\sum_{k=1}^\infty\delta_k^2<+\infty$. Let $c_1=0$ and
\begin{equation*}
c_k\coloneq\mathbb E\Big[\sum_{i=p_{k-1}+1}^{\min(n_1,n_2)}\sigma_i(\widetilde{Y}^{k-2})^2-\sum_{i=p_{k-1}+\ell+1}^{\min(n_1,n_2)}\min\big(\sigma_i(\widetilde{Y}^{k-1}),\tau\big)^2\Big],\quad k>1,
\end{equation*}
and assume that there exists a constant $C<\infty$ such that
\begin{equation}\label{eq_hyp_c}
\sum_{i=1}^{\infty}(c_i)_+\le C,\qquad (c_i)_+\coloneq\max(c_i,0),\ i\ge1.
\end{equation}
Then
\begin{equation}\label{eq:rsvtr_conv}
\limsup_{k\to\infty}\mathbb E\left[\|\widetilde X^{k}-X^*\|_F^2\right]\leq \Big[\frac{4\|\lambda^*\|_2^2}{\beta_1}+\Big(\frac{4}{\beta_1}+2\Big)C\Big]e^{\left(\frac{4}{\beta_1}+2\right)D},
\end{equation}
where $\beta_1\coloneq\frac{(2-\delta_1)\delta_1}{1+2\delta_1^2}$.
\end{theorem}

\begin{proof}
For every realization of the process, the assumptions of Theorem~\ref{theorem_bound_recycling} are satisfied, and therefore the bound in \eqref{RSVT_error_bound} holds.
Taking expectations, we obtain the following bound, for any $k\geq 2$
\begin{equation*}
    \mathbb E\left[\|\mathbb X^k\|_F^2\right]\leq c_k+\delta^2_{k-1}\mathbb{E}\left[\|\widetilde X^{k-1}-X^*\|_F^2\right].
\end{equation*}
    Substituting this bound into the inequality \eqref{eq_bound_con_st} of Theorem \ref{th_conv_st}, we obtain
\begin{align*}
\mathbb E\left[\|\widetilde X^{T+1}-X^*\|_F^2\right]\leq&\;
     \frac{4}{\beta_T} \left(\|\lambda^*\|_2^2 +\sum_{i=1}^T\frac{\left(c_i+\delta^2_{i-1}\mathbb{E}\left[\|\widetilde X^{i-1}-X^*\|_F^2\right]\right)}{\pi_{i}} \right)\nonumber\\
&\;+4\sum_{i=1}^T\delta_{i}\left(\frac{1}{2}+\delta_{i}\right)\left(c_i+\delta^2_{i-1}\mathbb{E}\left[\|\widetilde X^{i-1}-X^*\|_F^2\right]\right)\\
&\; +2\left(c_{T+1}+\delta^2_{T}\mathbb{E}\left[\|\widetilde X^{T}-X^*\|_F^2\right]\right).
\end{align*}
%Let $(c_i)_+\coloneq\max(c_i,0)$. 
Since $c_i\le (c_i)_+$, the inequality above still holds with $c_i$ replaced by $(c_i)_+$.
Rearranging the terms of the inequality and noting that for any $i\geq1$ it holds
(i) $\pi_i\geq\pi_1 = 1+2\delta^2_1\geq1$ and (ii) $\delta_{i}\left(\frac{1}{2}+\delta_{i}\right)\leq \frac{1}{2}$ since the sequence $\{\delta_k\}$ satisfies \eqref{eq:deltak_condition},
and for any $T\ge 1$, $\beta_T \geq\beta_1=\frac{(2-\delta_1)\delta_1}{1+2\delta^2_1}>0$, we obtain
{\small
\begin{align*}
\mathbb E\left[\|\widetilde X^{T+1}-X^*\|_F^2\right]\leq&\;\frac{4\|\lambda^*\|_2^2}{\beta_1}+\sum_{i=1}^T\left(\frac{4}{\beta_1}+2\right)(c_i)_++2(c_{T+1})_+\\
&\;+\sum_{i=2}^T\left(\frac{4}{\beta_1}+2\right)\delta^2_{i-1}\mathbb{E}\left[\|\widetilde X^{i-1}-X^*\|_F^2\right]+2\delta^2_{T}\mathbb{E}\left[\|\widetilde X^{T}-X^*\|_F^2\right].
\end{align*}}
Shifting the summation index, we have
{\small
\begin{align*}
\mathbb E\left[\|\widetilde X^{T+1}-X^*\|_F^2\right]&\leq\frac{4\|\lambda^*\|_2^2}{\beta_1}+\left(\frac{4}{\beta_1}+2\right)\sum_{i=1}^{T+1}(c_i)_+ +\left(\frac{4}{\beta_1}+2\right)\sum_{i=1}^T\delta^2_{i}\mathbb{E}\left[\|\widetilde X^{i}-X^*\|_F^2\right].
\end{align*}
}

Finally, the result follows by applying the Discrete Gronwall Lemma\footnote{See  Lemma~\ref{lemma_gronwall} with $a_{k} = \mathbb{E}\big[\|\widetilde X^{k}-X^*\|_F^2\big]$, $A_{k} = \frac{4\|\lambda^*\|_2^2}{\beta_1}+\left(\frac{4}{\beta_1}+2\right)\sum_{i=1}^{k}(c_i)_+$ (which is non-decreasing since $(c_i)_+ \ge 0$), and $b_k=\left(\frac{4}{\beta_1}+2\right)\delta_k^2\ge 0$, and setting $k = T+1$.}. In particular, for any $T\geq1$ we have
\begin{align*}
    \mathbb E\big[\|\widetilde X^{T+1}-X^*\|_F^2\big]&\leq\left( \frac{4\|\lambda^*\|_2^2}{\beta_1}+\left(\frac{4}{\beta_1}+2\right)\sum_{i=1}^{T+1}(c_i)_+\right)\prod_{j=1}^{T}\left(1+\left(\frac{4}{\beta_1}+2\right)\delta_j^2\right)\\
    &\leq\left[\frac{4\|\lambda^*\|_2^2}{\beta_1}+\left(\frac{4}{\beta_1}+2\right)C\right]e^{\left(\frac{4}{\beta_1}+2\right)D}.
\end{align*}
\end{proof}

\begin{remark}
  The assumption in \eqref{eq_hyp_c} is equivalent to requiring the positive parts of $c_k$ to be summable. Here $c_k$ measures the expected value of the spectral information loss at iteration $k$ by comparing the squared singular values of $\widetilde{Y}^{k-2}$ past index $p_{k-1}$ against those of $\widetilde{Y}^{k-1}$ past index $p_{k-1} + \ell$, capped at $\tau$.
Assumption~\eqref{eq_hyp_c} is satisfied, for example, if $\sum_k\mathbb E\big[\sum_{i>p_{k-1}}\sigma_i(\widetilde Y^{k-2})^2\big]<\infty$, or if $\operatorname{rank}(\widetilde Y^{k-2})\le p_{k-1}$ for all $k$ large enough.

  Moreover, as $\widetilde{Y}^{k-2}$ and $\widetilde{Y}^{k-1}$ progressively approach each other across iterations, which is the core idea behind this method, we expect $c_k$ to get smaller and smaller because their singular values converge as well.
\end{remark}

\begin{remark}
The bound established in Theorem \ref{th:rsvtr_conv} indicates that the averaged sequence of iterates does not converge exactly to the optimal solution $X^*$, but rather reaches an asymptotic error floor. This residual error depends on the algorithmic parameter $\delta_k$, and on the singular values of the matrices $\{\widetilde{Y}^k\}$. Therefore, although we do not theoretically reach  convergence to $X^*$, this result is still crucial as it guarantees that the sequence remains bounded and does not diverge. As demonstrated in section~\ref{sec_Numerical_results}, this bound is conservative and does not capture the strong empirical performance of this method.
    
     \end{remark}

\begin{example}{\rm
To evaluate the performance of this method against previous approaches, we use the same test case and simulation parameters as in Example~\ref{EX1}. In this case we choose a number of power iterations equal to $q=2$ for Algorithm~\ref{alg:RSVT_recycling}, the details of the implementation will be explained in section \ref{subsec:implementation}.
\begin{table}[t!]
     \centering
     \small
          \tabcolsep5.1pt 
\begin{tabular}{ccccc}
%\hline
	\textbf{Solver} & 	$k$ & 	$E_A$ & 	\textbf{Time} (s) & 	\textbf{Recovered Rank} \\ 
\hline
SVT &26& 1.44e-06 & 20 & 40 \\
%RSVT w/ q=6 & 26 & 1.44e-06 & 11 & 40 \\
RSVT w/ $q=6$ & 26 & 1.44e-06 & 13.6 & 40 \\
\name{} &26 & 1.44e-06 & 4.05 & 40\\

\end{tabular}
    \caption{Reconstruction of a rank-40 matrix with $50\%$ of known entries with  SVT, RSVT with $q=6$ power iterations, and the RSVT method with recycling. Same dataset as in Example~\ref{EX1}.}
    \label{tab:RSVTRvsSVT}
\end{table}
As shown in Table~\ref{tab:RSVTRvsSVT}, 
RSVT with recycling (\name{}) is able to further cut down the computational timing needing only $4$ seconds to converge; $5\times$ faster than standard SVT and $3\times$ faster than RSVT with power iterations.
These preliminary tests demonstrate that \name{} is particularly valuable for large-scale matrix completion problems. This efficiency is further validated in the following section, which presents experiments conducted on real-world datasets.
}
\end{example}

\section{Numerical results}\label{sec_Numerical_results}
In this section, we present some numerical results to assess the performance of the proposed RSVT with recycling (\name{}) method. The evaluation is conducted across two experimental settings: synthetic (random) tests and real-world datasets. Specifically, we compare the performance of \name{} against the original SVT algorithm, which serves as our baseline.

We evaluate the accuracy and efficiency of the methods by comparing their computation times (in seconds) and specific error performance. For random tests we used the relative error $E_A$ defined in Example \ref{EX1}.
For real world tests, the datasets $\Omega$ are split into a training set used by the algorithms, and a test set kept hidden during computation. Hence, the reconstruction accuracy is evaluated exclusively on the test entries using the Root Mean Square Error (RMSE)
\begin{equation}\label{eq:rmse}
    RMSE_T = \sqrt{\frac{1}{m_T} \sum_{(i,j) \in \Omega_T} \left( A_{ij} - X^{opt}_{ij} \right)^2}
    = \|\mathcal P_{\Omega_T}(A)-\mathcal P_{\Omega_T}(X^{opt})\|_F/\sqrt{m_T},
\end{equation}
where $m_T$ is the cardinality of the test set $\Omega_T$ and $X^{opt}$ is the reconstructed matrix.

\subsection{Implementation details}\label{subsec:implementation}
All numerical experiments were conducted in MATLAB R2026a on an Intel Ultra 9 processor with 128GB DDR5 RAM. 
SVT and \name{} have been implemented following Algorithms \ref{alg:svt} and Algorithms \ref{alg:RSVT_recycling}-\ref{alg:rsvd}, respectively, starting from the implementation of SVT available at \url{https://candes.su.domains/software/svt/code.html} that employs an adaptive strategy for estimating the rank (see the discussion in Section \ref{sec_SVT}). 
In particular, SVT computes the truncated SVD using the PROPACK package \cite{larsen2004propack}, while \name{}  computes the economy-size SVD of the sketched matrices using the standard MATLAB {\tt svd} function.

Following~\cite[Section~5.1.3]{cai2010singular}, the initial guess $Y^0$ is chosen as $Y^0 = k_0\delta_0 \mathcal P_\Omega(A)$, where $k_0$ is defined as the integer satisfying
$\tau/(\delta_0 \|\mathcal P_{\Omega}(A)\|_2) \in (k_0-1, k_0].$

Finally,  a {\em refresh} strategy is implemented in \name{}. As previously discussed, at each iteration we recycle a number of right singular vectors equal to the estimated rank; however, if the number of available singular vectors is insufficient, a complete RSVD is performed using both the oversampling and power iterations technique (see Line \ref{alg:refresh} of Algorithm \ref{alg:RSVT_recycling}).

Regarding the parameter configuration, we set in the converging test the values $tol = 10^{-6}$ for the random tests (section~\ref{Random tests}) and $tol = 10^{-3}$ for the real-world experiments (sections~\ref{Real-world dataset1}-\ref{Real-world dataset2}). The step sizes $\delta_k$
are fixed constant equal to $\delta = 1.99$ for the real world tests and to $\delta = 1.2\,n_1n_2/m$ for the random ones. For \name{}, we set $q=2$ power iterations and oversampling parameter $\ell=5$.

The thresholding parameter $\tau$ and the maximum number of iterations $k_{max}$ for both algorithms have been selected empirically to ensure the best performance of the solvers and will be specified in the next sections.

When dealing with the reconstruction of large-scale matrices, memory constraints can often make it impossible to store the entire matrix in memory. To address this issue, we implemented a sparse version of the \name{}. Instead of constructing the full matrix $X^k$ at each iteration, this version only stores the reconstructed entries at the known positions, which are sufficient to compute the approximation error and evaluate the stopping criterion. Once the maximum number of iterations is reached or the stopping criterion is satisfy, we reconstruct and directly save only the missing data, thereby avoiding the creation of the full-dimensional matrix while exploiting sparsity.

\subsection{Random tests}\label{Random tests}

In this section we discuss some tests on random matrices. We evaluate the performance of \name{} against the original SVT by varying the dimension ratios, the rank, and percentage of observed data in the matrix $A$ to recover. Due to the randomized nature of the \name{}, 20 independent runs were performed for each case, and the reported values represent the arithmetic average.

Following the same strategy of Example \ref{EX1}, the test matrices $A \in \mathbb{R}^{n_1 \times n_2}$ of rank $r$ were generated as $A = A_L A_R^T$, where the factors $A_L \in \mathbb{R}^{n_1 \times r}, A_R \in \mathbb{R}^{n_2 \times r}$ contain independent and identically distributed (i.i.d.) Gaussian entries. The subset of observed entries $\Omega$ was selected uniformly at random.% with cardinality $m$. 

%%%%%%%%%%%%%%%%%%%%%%%%%%%%%%%%%%%%%%%%%%%%%%%
\begin{table}[t]
\centering
\small
\begin{tabular}{ccccccc}
\toprule
$n_1 \times n_2$ & \multicolumn{2}{c}{$E_A$} & \multicolumn{2}{c}{\textbf{Time} (s)} & \multicolumn{2}{c}{\textbf{No. Iterations}} \\ \hline
& SVT & \name{} & SVT & \name{} & SVT & \name{}\\ \hline
$ 1000\times 1000$&1.77e-06 & 1.78e-06 & 3.50 & 1.20 & 44 & 44 \\
$2000\times 1000$&1.30e-06 & 1.31e-06 & 8.69 & 1.30 & 30 & 30 \\
$3000\times 1000$&1.31e-06 & 1.31e-06 & 9.20 & 1.70 & 25 & 25 \\
$4000\times 1000$&8.96e-07 & 8.97e-07 & 12.51 & 2.61 & 23 & 23 \\
$5000\times 1000$&1.08e-06 & 1.08e-06 & 13.88 & 2.93 & 21 & 21\\
$6000\times 1000$&8.82e-07 & 8.83e-07 & 17.18 & 3.41 & 20 & 20 \\
\midrule
\textbf{Rank} & \multicolumn{2}{c}{$E_A$} & \multicolumn{2}{c}{\textbf{Time} (s)} & \multicolumn{2}{c}{\textbf{No. Iterations}}  \\ \hline
 & SVT &  \name{} & SVT  & \name{} & SVT &  \name{}  \\ \hline
10&9.24e-07 & 4.62e-07 & 2.63 & 0.68 & 15 & 15 \\
30&1.17e-06 & 5.88e-07 & 4.77 & 0.95 & 19 & 19 \\
50&1.20e-06 & 6.02e-07 & 7.63 & 1.49 & 23 & 23 \\
70&1.17e-06 & 7.60e-07 & 13.43 & 3.62 & 27 & 35 \\
90&6.18e-06 & 8.76e-07 & 79.72 & 5.89 & 33 & 41 \\
\midrule
\textbf{\% } & \multicolumn{2}{c}{$E_A$} & \multicolumn{2}{c}{\textbf{Time} (s)} & \multicolumn{2}{c}{\textbf{No. Iterations}}  \\ \hline
 & SVT &  \name{} & SVT  & \name{} & SVT &  \name{}  \\ \hline
10&2.45e-02 & 2.46e-02 & 557.03 & 9.74 & 500 & 500 \\
20&1.21e-04 & 1.21e-04 & 5.57 & 1.80 & 65 & 65 \\
30&1.16e-04 & 1.16e-04 & 5.58 & 1.37 & 35 & 35 \\
40&1.05e-04 & 9.55e-05 & 4.83 & 1.21 & 25 & 22 \\
50&8.20e-05 & 9.83e-05 & 2.99 & 1.14 & 18 & 16 \\
60&7.59e-05 & 7.42e-05 & 3.05& 1.23 & 14 & 12 \\
\bottomrule

\end{tabular}
\caption{Performance comparison between SVT and \name{}. Top table: rank $40$ with different dimension ratios ($60\%$ observed entries). Mid-table: $5000 \times 1000$ random matrices with increasing rank ($60\%$ observed entries). Bottom table: $4000 \times 1000$, rank 40, varying the percentage of known entries ($\%$).}
\label{tab:rank}
\end{table}
%%%%%%%%%%%%%%%%%%%%%%%%%%%%%%%%%%%%%%%%%%%%%%%

\textbf{Performance under varying dimension ratio.}
The first experiment is conducted to understand the behavior of our new method when the ratio between $n_1$ and $n_2$ is increasing. In particular, we fix $n_2=1000$ and increase $n_1$ from 1000 up to 6000. In all these cases, we chose matrices of rank 40, with $60\%$ of observed data, and set $\tau=1500$ and $k_{\max}=150$.
    
Table \ref{tab:rank} (top) summarizes the numerical results obtained moving from square matrices $1000\times1000$ to highly rectangular ones $6000\times1000$. As the dimension ratio increases, the relative approximation error remains remarkably stable, of the order of $10^{-6}$ for both algorithms. While in the literature it is well known that the methods that exploit random sketching computationally outperform their deterministic counterparts especially when applied to (very) tall matrices~\cite{li2018randomized, halko2011finding}, our proposed algorithm remains highly effective regardless of the specific dimension ratio. Across all these variations, the proposed \name{} exhibits the exact same convergence behavior and accuracy as the standard SVT. The most crucial distinction, however, lies in the execution time and the overall scalability of the algorithms. As the row dimension grows, the computational cost increases for both methods, but at different rates. The time required by standard SVT grows steeply, reaching 17.18 seconds for the largest configuration. In contrast, \name{} scales exceptionally well, managing the $6000\times1000$ case in just 3.41 seconds. This results confirm that our recycling strategy efficiently handles larger matrices without sacrificing accuracy.

\textbf{Performance under varying matrix rank.}
The second experiment evaluates the performance of the proposed method as the rank increases.
For this experiment we choose a matrix of dimension $5000\times1000$ and with $60\%$ of observed entries and evaluate the impact of the matrix rank $r$ on the performance of both algorithms, focusing specifically on their accuracy, computational efficiency, and scalability. The rank varies from $10$ to $90$, while the remaining parameters are kept fixed. We set $\tau=1500$ and $k_{\max}=150$.
This experiment was conducted because the fundamental assumption in matrix completion is that the matrix that has to be reconstructed is low-rank. Consequently, as the rank increases, the reconstruction problem becomes significantly more challenging, and we aimed to evaluate the robustness of our algorithm under these conditions.

 The corresponding numerical results are summarized in Table \ref{tab:rank} (center). 
    Regarding reconstruction accuracy, the proposed \name{} consistently outperforms the standard SVT across all tested ranks, maintaining a relative error that is roughly a factor of two smaller for lower ranks, and significantly more stable as $r$ increases. Remarkably, when the rank reaches $r=90$, the standard SVT experiences a sharp degradation in accuracy. Conversely, \name{} shows a very robust behavior, keeping the error well below $10^{-6}$. 
The core advantage of the proposed method becomes prominent when analyzing the computational cost and scalability. Both methods experience an increase in execution time as the rank grows, which is expected due to the greater algebraic complexity. However, the standard SVT scales poorly: its execution time increases significantly for higher ranks, going from $13.43$ seconds at $r=70$ to $79.72$ seconds at $r=90$. On the contrary, \name{} exhibits excellent scalability, demonstrating a nearly linear time growth that reaches only $5.89$ seconds for $r=90$. 

\textbf{Performance under varying percentage of known entries.}
This last experiment aims to evaluate the performance of \name{} compared to SVT as the percentage of known data varies from 10\% to 60\%. The matrices used for the tests have dimensions of $4000 \times 1000$ and rank 10. We set $k_{\max}=500$. The threshold parameter was set to $\tau=2000$ for percentages from $10\%$ to $40\%$, and to $\tau=2500$ for the remaining ones.
Specifically, this experiment was designed to evaluate the behavior of our proposed algorithm under low sampling ratios (i.e., when the number of known entries is small), which makes the reconstruction problem particularly challenging.

The experimental results reported in Table~\ref{tab:rank} (bottom) show
that both methods exhibit almost identical behavior in terms of accuracy across the entire range of known entries. For a very low sampling ratio ($10\%$), both algorithms reach the maximum allowed budget of $500$ iterations without fully converging, resulting in a relative error of approximately $2.4 \times 10^{-2}$. As the percentage of known entries increases from $20\%$ to $60\%$, the reconstruction error drastically drops and stabilizes around $10^{-4}$ or lower.

However, a massive discrepancy emerges when analyzing the computational efficiency. The execution times in Table~\ref{tab:rank} highlight the remarkable speedup achieved by \name{}. At $10\%$ of known entries, while SVT requires an extensive CPU time of $557.03$ seconds, \name{} completes the task in $9.74$ seconds, yielding a speedup factor of over $57\times$. 

A similar efficiency gap is observed for higher sampling ratios, although the difference becomes less pronounced. For instance, at $20\%$ and $30\%$ known entries, both algorithms require exactly the same number of iterations ($65$ and $35$ respectively), yet \name{} is roughly $3$ to $4$ times faster than SVT. Finally, for percentages between $40\%$ and $60\%$, \name{} even manages to slightly reduce the total number of iterations compared to SVT, further lowering the total execution time down to approximately $1.1$ seconds.
\begin{remark}
    From our numerical experiments, we observed that the subspace refresh strategy (namely, computing a full randomized SVD because of insufficient available right singular vectors) occurs exclusively during the first three iterations (typically only at the first and second step). Furthermore, this refresh mechanism is executed at most 10 times in total throughout the entire process.
\end{remark}
\subsection{Real-world datasets: MovieLens}\label{Real-world dataset1}
To evaluate the performance of the proposed algorithms in a real-world scenario, we utilize the MovieLens 100k dataset (collected by GroupLens Research \cite{harper2015movielens}). The dataset contains $943$ users and $1682$ movies, for a total of approximately $100,000$ ratings on an integer scale from $1$ to $5$. Each user has rated at least $20$ movies. We construct a rating matrix $A \in \mathbb{R}^{943 \times 1682}$, removing any columns corresponding to movies with no ratings. In this case, we set $k_{\max}=500$, $\tau=30$, and oversampling parameter $\ell=20$ for \name{}.

This dataset presents two main challenges: high sparsity, with only about $5\%$ of entries observed in a highly non-uniform distribution, and user bias, as average ratings range from $1.5$ to $4.9$. To mitigate this bias, we subtract each user's mean rating from the observed entries before completion and add it back afterward.  

To compare SVT to our proposed algorithm we use RMSE$_T$ defined in (\ref{eq:rmse}), where the test set is given by $20\% $ of ratings and the training set is given by the other $80\%$.
 For SVT implementations, an RMSE around $1.0$ is expected. Numerical convergence is achieved with a rank as low as $280$. This confirms the low-rank hypothesis, showing that the preference matrix can be effectively compressed into a lower-dimensional subspace.

\begin{table}[t]
    \centering
    \small
    \begin{tabular}{ccccc}

\textbf{Solver} & \textbf{Nr. of Iterations} & \textbf{RMSE$_T$} & \textbf{Time} (s) & \textbf{Recovered Rank}\\ 
\hline
SVT & 112 & 1.03 & 74.1 & 282 \\
\name{} &129 & 1.03 & 11.6 & 260\\ 

\end{tabular}
    \caption{Numerical results on MovieLens dataset.}
    \label{tab:movielens}
\end{table}

\begin{figure}[t]
        \centering
        \begin{tikzpicture}
        \begin{axis}[
            legend entries={SVT, \name{}},
         %    legend to name=named5,
             legend style={text=black},
 legend cell align=left,
xlabel={Time [s]},
ylabel={$\|P_\Omega(A-X_k)\|_F/\|A\|_F$},
       height = .2 \textheight,
         width = .95 \textwidth,
xmax = 74,
xmin = 0,
ymin = 1e-3, ymax = 1,
ymode = log
]
\addplot[thick, mark=none, blue] table {data/Movielens_timecum_SVT};
\addplot[thick, mark=none, red] table {data/Movielens_timecum_RSVTR};
\end{axis}
     \end{tikzpicture}
%\vspace{0.4cm}     
\begin{center}
%\pgfplotslegendfromname{named5}
\end{center}
           \caption{Relative error on known entries against the cumulative computing time
for SVT and RSVT with recycling on the MovieLens dataset.}
    \label{fig:movielensErrTime}
     \end{figure}
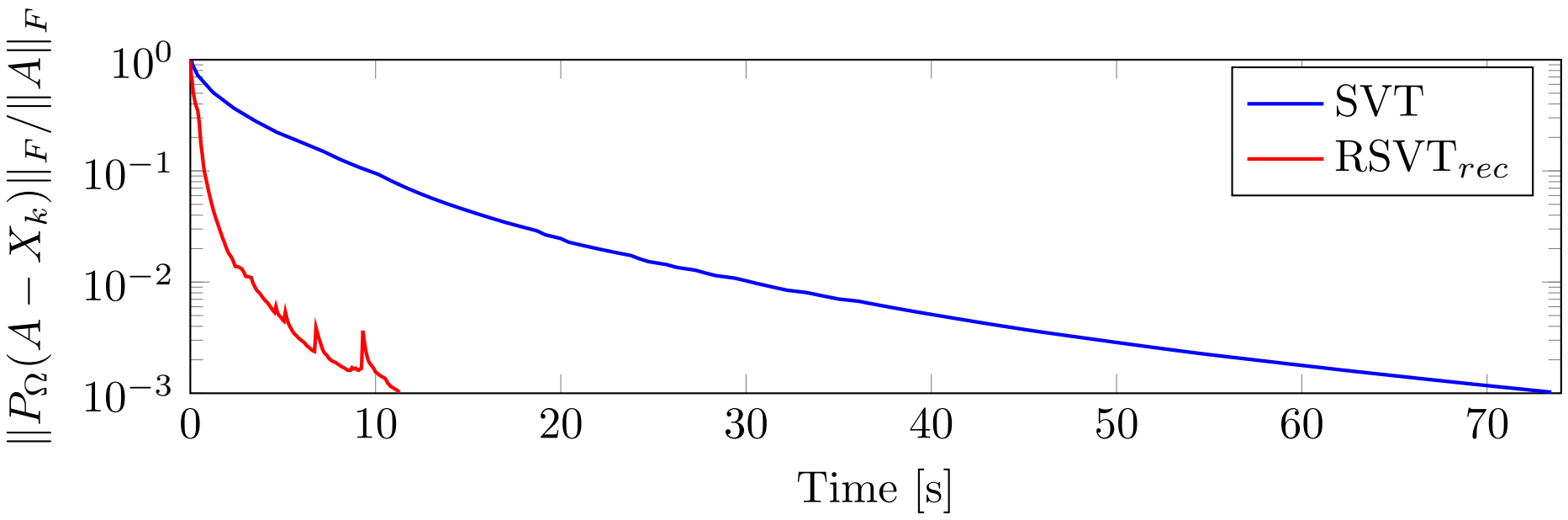
Table \ref{tab:movielens} summarizes the performance comparison between the standard SVT and \name{}. The numerical results clearly demonstrate the computational efficiency of our proposed approach. While both algorithms achieve an identical prediction accuracy with a  RMSE$_T$ of $1.03$, the \name{} drastically reduces the execution time. Specifically, the proposed method requires only $16.2$ seconds to converge, compared to the $74.5$ seconds demanded by the standard SVT, yielding a speedup factor of $6.4$. This significant speedup is achieved despite a slight increase in the total number of iterations ($129$ vs $112$), which highlights that the computational cost per iteration is remarkably lower thanks to the combined effect of randomized SVD and subspace recycling. Besides the lower cost per iteration, Figure~\ref{fig:movielensErrTime} shows
that the proposed algorithm is also more efficient in terms of convergence: for
any given value of the relative residual, which is the quantity monitored by the
stopping criterion, \name{} reaches it faster than SVT. 

Furthermore, both methods successfully capture the underlying low-rank structure of the rating matrix. The standard SVT recovers a rank of $282$, whereas the \name{} converges to a slightly lower rank of $260$. This confirms the low-rank hypothesis for the MovieLens dataset and proves that the proposed randomized framework preserves the structural properties of the target matrix without sacrificing reconstruction quality. 
Although the matrix is small enough to be stored in memory, the sparse
implementation of \name{} matches the accuracy of SVT in a fraction of the
computing time. This makes the sparse implementation of \name{} a practical alternative to SVT on large-scale
problems, where storing the full matrix is not possible.

\subsection{Real-world datasets: wind turbine dataset}\label{Real-world dataset2}
The analyzed dataset consists of one year of SCADA measurements collected at 10-minute intervals from a wind farm in Kedros, Greece, comprising six 2.3 MW Enercon E-82 wind turbines \cite{silei2023recovering}. The measured features are the average, minimum, and maximum values of wind speed, rotor speed, and active power output, along with ambient temperature. To enable reliable energy analysis, a data preprocessing workflow was applied to handle missing recordings and filter out physical inconsistencies caused by sensor anomalies.

Each day contains $144$ timestamps for each of the $6$ turbines. The measurements of each day are arranged with $144$ rows and $60$ columns: each row corresponds to a $10$-minute
timestamp ($144$ per day) and the $60$ columns collect the $10$ features of each
of the $6$ turbines. To restore unobserved or corrupted entries via matrix completion, an observed index set $\Omega$ is defined; for inconsistent records, only wind speed and theoretical power are retained as reliable. 

Model performance is evaluated by masking an additional $10\%$ randomly selected valid timestamps as a test set. Prior to matrix completion, features are scaled into $[0, 1]$ using fixed global upper bounds ($41.2\text{ m/s}$, $25.78\text{ rpm}$, $2715\text{ kW}$) and subsequently denormalized. 
We set $k_{\max}=1000$, $\tau=800$, and $q=4$ for \name{}.

%%%%%%%%%%%%%%%%%%%%%%%%%%%%%%%%%%%%%%%%%%%%%%
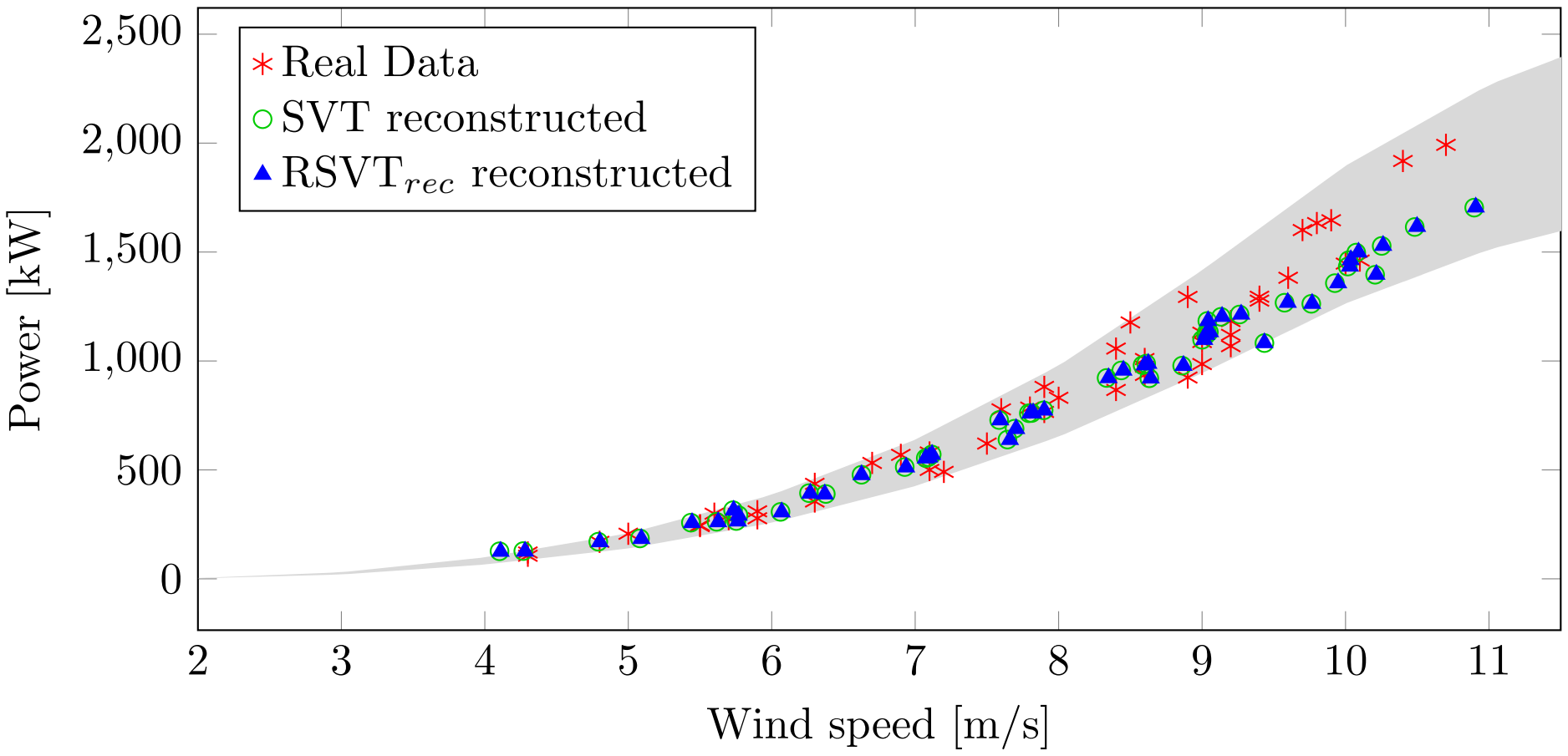
\begin{figure}[tbp]
\centering
\begin{tikzpicture}
\begin{axis}[
    width=0.95\linewidth,
    height=0.5\linewidth,
    xlabel={Wind speed [m/s]},
    ylabel={Power [kW]},
    xmin=2, xmax=11.5,
    legend pos=north west,
    legend cell align={left}
]
    % --- 1. Area Grigia (Fill between) ---
    \addplot[
    draw=none,
    name path=upper,
    forget plot] table [ x index=0, y index=2] {data/bounds_data.txt};

\addplot[
    draw=none,
    name path=lower,
    forget plot] table [ x index=0, y index=1] {data/bounds_data.txt};

\addplot[
    gray!30,
    forget plot] fill between[of=upper and lower];

    % --- 2. Real Data (Asterischi rossi) ---
    \addplot[
        only marks,
        mark=asterisk,
        red,
        mark size=2.5pt
    ] table [x=x, y=y] {data/real_data.txt};
    \addlegendentry{Real Data}

    % --- 3. SVT reconstructed (Cerchi verdi con riempimento ciano) ---
    \addplot[
        only marks,
        mark=o,
        draw=green!80!black,
        fill=cyan,
        mark size=2pt
    ] table [x=x, y=y] {data/svt_data.txt};
    \addlegendentry{SVT reconstructed}

    % --- 4. RSVT reconstructed (Triangoli blu) ---
    \addplot[
        only marks,
        mark=triangle*,
        blue,
        mark size=2pt
    ] table [x=x, y=y] {data/rsvt_data.txt};
    \addlegendentry{\name{} reconstructed}

\end{axis}
\end{tikzpicture}
\caption{Measured and reconstructed power on test entries of days 100, 101, and 102. The gray band delimits the power curve with its lower and upper limits. SVT and \name{} nearly overlap.}
\label{fig:wind_power}
\end{figure}
%%%%%%%%%%%%%%%%%%%%%%%%%%%%%%%%%%%%%%%%%%%%%%%

Figure~\ref{fig:wind_power} compares the measured and the reconstructed power on
test entries for the days $100$, $101$, and $102$. The gray area represents the acceptance band. Both methods follow the
power curve closely for wind speeds up to about $8$~m/s the reconstructed values accurately track the empirical data. At higher wind speeds, both algorithms display a minor systematic underestimation relative to the measured output. This systematic underestimation is primarily driven by the shrinkage intrinsic to nuclear norm minimization, which inherently biases high-magnitude reconstructed values toward zero. This effect is particularly noticeable at high wind speeds, where the power output reaches its upper scale.
%%%%%%%%%%%%%%%%%%%%%%%%%%%%%%%%%%%%%%%%%%%%%%%%%%%%%
     
     \begin{table}[t]
    \centering
    \small
    \begin{tabular}{ccccc}
\textbf{Solver} & \textbf{Nr. of Iterations} & \textbf{RSME$_T$} & \textbf{Time} (s) & \textbf{Recovered Rank}\\ 
\hline
SVT & 118 & 3.62e-01 & 56.3 & 42 \\
\name{} &121 & 3.65e-01 & 22.2 & 42
\end{tabular}
    \caption{Numerical results on wind turbine dataset.}
    \label{tab:winddata}
\end{table}
Table \ref{tab:winddata} summarizes the numerical comparison between SVT and \name{} on the wind turbine dataset. The results demonstrate that \name{} achieves virtually identical reconstruction quality and recovers the exact same matrix rank as standard SVT, but with significantly low computational time. 

%\vskip 10pt
Overall, these numerical and physical evaluations confirm the effectiveness of \name{} on real-world data. By combining randomized SVD approximations with subspace recycling, the proposed solver preserves both the reconstruction accuracy and the intrinsic low-rank structure of the target matrix, while achieving a significantly computational speedup compared to standard SVT. These results demonstrate that \name{} offers a highly efficient and reliable alternative for real-time data imputation and large-scale matrix completion problems.

\section{Conclusions}\label{sec_Conclusions}

This work explored the integration of randomized methods into the SVT algorithm as an alternative to the standard SVD computation, with the aim of improving its computational efficiency for large-scale matrix completion problems. Such randomization introduces an approximation error that, to our knowledge, has never been addressed in the convergence analysis of SVT. We developed a theoretical framework to investigate the convergence properties of the algorithm in the presence of stochastic error. The general results were then specialized to the case of the RSVD technique.
To further improve computational efficiency, we introduced a subspace recycling strategy and extended the theoretical analysis to include this approach. Finally, numerical tests confirm the advantages of the proposed methods over standard SVT, showing empirical performance that even exceeds the derived theoretical bounds.

Future research will investigate adaptive parameter selection strategies aimed at further enhancing the computational efficiency of the proposed algorithm.

\section*{Acknowledgments}
The work of L.B., D.P., and M.P. was partially supported by INdAM-GNCS under the
project CUP  E53C25002010001.  The research of M.P.  was  partially granted by the Italian Ministry of University and Research (MUR) through the PRIN 2022 ``MOLE: Manifold constrained Optimization and LEarning'',  code: 2022ZK5ME7 MUR D.D. financing decree n. 20428 of November 6th, 2024 (CUP B53C24006410006). 

Preliminary results on \name{} can be found in the Master Thesis of Mattia Suzzi~\cite{Suzzi} for which D.P. served as advisor.

\appendix
%%%%%%%%%%%%%%%%%%%%%%%%%%%%%%%%%%%%%%%%%%%
% APPENDIX
%%%%%%%%%%%%%%%%%%%%%%%%%%%%%%%%%%%%%%%%%%%

\section{Technical lemmas and useful definitions}
First we recall the definition of Bregman distance of a function.
\begin{definition}[Bregman distance]\label{def_Bregman_dis}
    If $f\colon \mathbb{R}^{n_1\times n_2}\to\mathbb{R}$ is a convex function, the Bregman distance between $X$ and $\bar{X}$ under $f$ and $\bar{Y}\in \partial f(\bar{X})$ is defined as:
    \begin{equation}\label{eq_Bregman_dis}
        D^{\bar{Y}}_f(X,\bar{X})=f(X)-f(\bar{X})-\langle X-\bar{X},\bar{Y}\rangle.
    \end{equation}
\end{definition}

The following lemma collects some properties of the functions involved in Section \ref{sec:Stochastic_convergence_analysis}.

\begin{lemma}\label{lemma_properties}
 Let $f_\tau$ be as in \eqref{PB_SVT}. Then,
\begin{enumerate}\itemsep0pt
\item[(a)]  $f_\tau$ is $1$-strongly convex, and $f_\tau^*$ is differentiable and $1$-strongly smooth, with $\nabla f_\tau^*(Y)=\mathcal{S}_\tau(Y)$ for $Y\in\R^{n_1\times n_2}$;
\item[(b)] for every $X,\bar X\in\mathbb{R}^{n_1\times n_2}$ and $\bar Y\in\partial f_\tau(\bar X)$,
\begin{equation}
D_{f_\tau}^{\bar Y}(X,\bar X)\ge\tfrac12\|X-\bar X\|_F^2.
\end{equation}
\end{enumerate}
\end{lemma}
\begin{proof}
For the proof of (a) we refer to~\cite{lei2019analysis}. For (b) we refer to~\cite{cai2010singular}. 

\end{proof}

Then we provide a short proof of Lemma~\ref{lemma_lambda_opt}.
\begin{proof}[Proof of Lemma~\ref{lemma_lambda_opt}]
\begin{itemize}
    \item[i)] We omit the proof of the existence of $\lambda^*$ and the equation \eqref{eq_char_lambda*} and refer the reader to \cite[Lemma 8]{lei2019analysis} for details. To prove that $\lambda^*$ is a stationary point of $G$, we observe that
   \begin{equation*}
       \nabla G(\lambda^*)=\mathcal A\left(\nabla f^*_\tau(\mathcal A^*(\lambda^*))\right)-b=\mathcal{A}(X^*)-b=0.
   \end{equation*}
  % For the last equality we consider that $X^*$ satisfies the constraints.
   \item [ii)] For any $\lambda, \bar{\lambda} \in \mathbb{R}^m$, using the definition of $G$ and \cite[Lemma 3c]{lei2019analysis} applied to the function $f^*_\tau$, we have
\begin{align*}
    G(\lambda)-G(\bar \lambda)&=f_\tau^*(\mathcal A(\lambda))-\langle\lambda,b\rangle-\left(f_\tau^*(\mathcal A(\bar\lambda))-\langle\bar\lambda,b\rangle\right)\\
    &=\langle\nabla f^*_\tau(\mathcal A^*(\bar\lambda)),\mathcal A^*(\lambda-\bar\lambda)\rangle+\frac{1}{2}\|\mathcal A^* (\lambda-\bar\lambda)\|^2_2-\langle\lambda-\bar\lambda,b\rangle\\
    &=\langle\lambda-\bar\lambda,\mathcal A\left(\nabla f^*_\tau(\mathcal A^*(\bar \lambda))\right)-b\rangle+\frac{1}{2}\|\mathcal A^* (\lambda-\bar\lambda)\|^2_2\\
    &\leq \langle\lambda-\bar\lambda,\nabla G(\bar\lambda)\rangle+\frac{1}{2}\|\lambda-\bar\lambda\|^2_2.
\end{align*}
The explicit form of the gradient of the function $G$ is given in~\cite[Eq.~(22)]{lei2019analysis}, where it is used that $\nabla f_\tau^*(Y)=\mathcal S_\tau(Y)$ (see Lemma~\ref{lemma_properties} (a)).
\end{itemize}
\end{proof}

\begin{lemma}\label{lemma_estimation_grad_G}
        For any realization of $\{\mathbb X^k\}$, consider the function $G$ defined in \eqref{eq_def_G}, then the following inequality holds for any $\lambda^k$, $k\geq1$ defined in \eqref{eq_lambda_update}
    \begin{equation*}
        \|\nabla G(\lambda^k)\|_2^2\leq\|\lambda^{k}-\lambda^*\|_2^2,
    \end{equation*}
    where $\lambda^*$ is defined in Lemma \ref{lemma_lambda_opt}.
\end{lemma}
\begin{proof}
     For any $k\geq1$, by Lemma~\ref{lemma_lambda_opt} we have
    \begin{align*}
        \|\nabla G(\lambda^k)\|_2^2&=\|\nabla G(\lambda^k)-\nabla G(\lambda^*)\|_2^2 =\|\mathcal A\left(\mathcal S_\tau(\mathcal A (\lambda^{k})\right)-b-\mathcal A\left(\mathcal S_\tau(\mathcal A(\lambda^*))+b\right)\|_2^2\\
        &=\|\mathcal A\left(\mathcal S_\tau(\widetilde Y^{k-1})\right)-\mathcal A\left(\mathcal S_\tau(Y^*)\right)\|_2^2,
        \end{align*}
        where the last equality follows from Lemma~\ref{lemma_car_Y_lambda} and the definition of $Y^*$ in Lemma~\ref{lemma_dis_G_diff}. By the properties of $\mathcal S_\tau$ (see, e.g, \cite[Lemma 5.3]{nostroDet}) and the property $\|\mathcal A\|_2^2\leq 1$, we get
        \begin{align*}
        \|\nabla G(\lambda^k)\|_2^2
        \leq \|\widetilde Y^{k-1}-Y^*\|_2^2 =\|\mathcal{A}^*(\lambda^{k})-\mathcal{A}^*(\lambda^*)\|_2^2=\|\lambda^{k}-\lambda^*\|_2^2,
    \end{align*}
    where the first equality follows from Lemma~\ref{lemma_car_Y_lambda}.
\end{proof}

\begin{lemma}[Discrete Gronwall Lemma, see e.g.~\cite{clark1987short}]\label{lemma_gronwall}
Let $\{a_k\}_{k\ge1}$, $\{b_k\}_{k\ge1}$ be nonnegative sequences and $\{A_k\}_{k\ge1}$ a nonnegative, non-decreasing sequence such that
$a_{k+1}\le A_{k+1}+\sum_{j=1}^{k}b_ja_j$ for any $k\ge0.$ Then, for all $k\ge1$, $a_{k+1}\le A_{k+1}\prod_{j=1}^{k}(1+b_j)\le A_{k+1}\exp\Big(\sum_{j=1}^{k}b_j\Big).$
\end{lemma}
%%%%%%%%%%%%%%%%%%%%%%%%%%%%%%%%%%%%%%%%%%%

\bibliographystyle{siamplain}
\bibliography{bibliografia}

@article{Suzzi,
  title={{Efficient Matrix Completion via Randomization}},
  author={Suzzi, Mattia},
  note={AMSLaurea, University of Bologna},
  url={https://amslaurea.unibo.it/id/eprint/37625},
  year={2025},
}

@inproceedings{oh2015fast,
  title={{F}ast {R}andomized {S}ingular {V}alue {T}hresholding for {N}uclear {N}orm {M}inimization},
  author={Oh, Tae-Hyun and Matsushita, Yasuyuki and Tai, Yu-Wing and So Kweon, In},
  booktitle={Proceedings of the IEEE Conference on Computer Vision and Pattern Recognition},
  pages={4484--4493},
  year={2015}
}

@article{halko2011finding,
  title={{F}inding {S}tructure with {R}andomness: {P}robabilistic {A}lgorithms for {C}onstructing {A}pproximate {M}atrix {D}ecompositions},
  author={Halko, Nathan and Martinsson, Per-Gunnar and Tropp, Joel A},
  journal={SIAM review},
  volume={53},
  number={2},
  pages={217--288},
  year={2011},
  publisher={SIAM}
}

@article{ZhangetAL2018,
author = {Zhang, J. and Saibaba, A. K. and Kilmer, M. E. and Aeron, S.},
title = {{A Randomized Tensor Singular Value Decomposition Based on the t-Product}},
journal = {Numerical Linear Algebra with Applications},
volume = {25},
number = {5},
pages = {e2179},
year = {2018}
}

@article{cai2010singular,
  title={{A} {S}ingular {V}alue {T}hresholding {A}lgorithm for {M}atrix {C}ompletion},
  author={Cai, Jian-Feng and Cand{\`e}s, Emmanuel J and Shen, Zuowei},
  journal={SIAM Journal on optimization},
  volume={20},
  number={4},
  pages={1956--1982},
  year={2010},
  publisher={SIAM}
}

@article{rokhlin2010randomized,
  title={{A} {R}andomized {A}lgorithm for {P}rincipal {C}omponent {A}nalysis},
  author={Rokhlin, Vladimir and Szlam, Arthur and Tygert, Mark},
  journal={SIAM Journal on Matrix Analysis and Applications},
  volume={31},
  number={3},
  pages={1100--1124},
  year={2010},
  publisher={SIAM}
}

@article{LMaFit,
  title={{S}olving a {L}ow-{R}ank {F}actorization {M}odel for {M}atrix {C}ompletion by a {N}onlinear {S}uccessive {O}ver-{R}elaxation {A}lgorithm},
  author={Wen, Zaiwen and Yin, Wotao and Zhang, Yin},
  journal={Mathematical Programming Computation},
  volume={4},
  number={4},
  pages={333--361},
  year={2012},
  publisher={Springer}
}

@article{Relu26,
  title={{A}n {E}xtrapolated and {P}rovably {C}onvergent {A}lgorithm for {N}onlinear {M}atrix {D}ecomposition with the {ReLU} {F}unction},
  author={Gillis, Nicolas and Porcelli, Margherita and Seraghiti, Giovanni},
journal = {SIAM Journal on Mathematics of Data Science},
volume = {8},
number = {3},
pages = {738-765},
year = {2026},
}

@inproceedings{kim2020deep,
  title={{D}eep {N}eural {N}etwork {B}ased {M}atrix {C}ompletion for {I}nternet of {T}hings {N}etwork {L}ocalization},
  author={Kim, Sunwoo and Nguyen, Luong Trung and Shim, Byonghyo},
  booktitle={ICASSP 2020-2020 IEEE International Conference on Acoustics, Speech and Signal Processing (ICASSP)},
  pages={3427--3431},
  year={2020},
  organization={IEEE}
}

@article{boumal2015low,
  title={{L}ow-{R}ank {M}atrix {C}ompletion via {P}reconditioned {O}ptimization on the {G}rassmann {M}anifold},
  author={Boumal, Nicolas and Absil, P-A},
  journal={Linear Algebra and its Applications},
  volume={475},
  pages={200--239},
  year={2015},
  publisher={Elsevier}
}

@article{vandereycken2013low,
  title={{L}ow-{R}ank {M}atrix {C}ompletion by {R}iemannian {O}ptimization},
  author={Vandereycken, Bart},
  journal={SIAM Journal on Optimization},
  volume={23},
  number={2},
  pages={1214--1236},
  year={2013},
  publisher={SIAM}
}

@article{goyens2023nonlinear,
  title={{N}onlinear {M}atrix {R}ecovery {U}sing {O}ptimization on the {G}rassmann {M}anifold},
  author={Goyens, Florentin and Cartis, Coralia and Eftekhari, Armin},
  journal={Applied and Computational Harmonic Analysis},
  volume={62},
  pages={498--542},
  year={2023},
  publisher={Elsevier}
}

@article{silei2023recovering,
  title={{R}ecovering {C}orrupted {D}ata in {W}ind {F}arm {M}easurements: {A} {M}atrix {C}ompletion {A}pproach},
  author={Silei, Mattia and Bellavia, Stefania and Superchi, Francesco and Bianchini, Alessandro},
  journal={Energies},
  volume={16},
  number={4},
  pages={1674},
  year={2023},
  publisher={MDPI}
}

@article{bellavia2025inexact,
  title={{A}n {I}nexact {A}lternating {P}rojection {M}ethod with {A}pplication to {M}atrix {C}ompletion},
  author={Bellavia, Stefania and Rebegoldi, Simone and Silei, Mattia},
  journal={Computational Optimization and Applications},
  pages={29--74},
  year={2026},
  publisher={Springer},
  volume={95}
}

@article{loraine,
  title={{L}oraine--{A}n {I}nterior-{P}oint {S}olver for {L}ow-{R}ank {S}emidefinite {P}rogramming},
  author={Habibi, Soodeh and Ko{\v{c}}vara, Michal and Stingl, Michael},
  journal={Optimization Methods and Software},
  volume={39},
  number={6},
  pages={1185--1215},
  year={2024},
  publisher={Taylor \& Francis}
}

@article{wang2025solving,
  title={{S}olving {L}ow-{R}ank {S}emidefinite {P}rograms via {M}anifold {O}ptimization},
  author={Wang, Jie and Hu, Liangbing},
  journal={Journal of Scientific Computing},
  volume={104},
  number={1},
  pages={33},
  year={2025},
  publisher={Springer}
}

@article{jacek1,
  title={{A}n {I}nexact {D}ual {L}ogarithmic {B}arrier {M}ethod for {S}olving {S}parse {S}emidefinite {P}rograms},
  author={Bellavia, Stefania and Gondzio, Jacek and Porcelli, Margherita},
  journal={Mathematical Programming},
  volume={178},
  number={1},
  pages={109--143},
  year={2019},
  publisher={Springer}
}

@article{jacek2,
  title={{A} {R}elaxed {I}nterior {P}oint {M}ethod for {L}ow-{R}ank {S}emidefinite {P}rogramming {P}roblems with {A}pplications to {M}atrix {C}ompletion},
  author={Bellavia, Stefania and Gondzio, Jacek and Porcelli, Margherita},
  journal={Journal of Scientific Computing},
  volume={89},
  number={2},
  pages={46},
  year={2021},
  publisher={Springer}
}

@article{survey2,
  title={{A} {S}urvey of {M}atrix {C}ompletion {M}ethods for {R}ecommendation {S}ystems},
  author={Ramlatchan, Andy and Yang, Mengyun and Liu, Quan and Li, Min and Wang, Jianxin and Li, Yaohang},
  journal={Big Data Mining and Analytics},
  volume={1},
  number={4},
  pages={308--323},
  year={2018},
  publisher={TUP}
}

@article{survey1,
  title={{A} {R}eview on {M}atrix {C}ompletion for {R}ecommender {S}ystems},
  author={Chen, Zhaoliang and Wang, Shiping},
  journal={Knowledge and Information Systems},
  volume={64},
  number={1},
  pages={1--34},
  year={2022},
  publisher={Springer}
}

@article{fpca,
  title={{F}ixed {P}oint and {B}regman {I}terative {M}ethods for {M}atrix {R}ank {M}inimization},
  author={Ma, Shiqian and Goldfarb, Donald and Chen, Lifeng},
  journal={Mathematical Programming},
  volume={128},
  number={1},
  pages={321--353},
  year={2011},
  publisher={Springer}
}

@article{apgl,
  title={{A}n {A}ccelerated {P}roximal {G}radient {A}lgorithm for {N}uclear {N}orm {R}egularized {L}inear {L}east {S}quares {P}roblems},
  author={Toh, Kim-Chuan and Yun, Sangwoon},
  journal={Pacific Journal of optimization},
  volume={6},
  number={615-640},
  pages={15},
  year={2010}
}

@article{CandesRecht2009,
	Author = {Cand{\`e}s, E.~J. and Recht, B.},
	Journal = {Foundations of Computational Mathematics},
	Number = {6},
	Pages = {717--772},
	Publisher = {Springer},
	Title = {{E}xact {M}atrix {C}ompletion via {C}onvex {O}ptimization},
	Volume = {9},
	Year = {2009}}

@article{harper2015movielens,
  title={{T}he {M}ovie{L}ens {D}atasets: {H}istory and {C}ontext},
  author={Harper, F Maxwell and Konstan, Joseph A},
 journal={ACM Transactions on Interactive Intelligent Systems (TiiS)},
  volume={5},
  number={4},
  pages={1--19},
  year={2015},
  publisher={Acm New York, NY, USA}
}

@article{wang2021fast,
  title={{F}ast {C}adzow’s {A}lgorithm and a {G}radient {V}ariant},
  author={Wang, H. and Cai, J.F. and Wang, T. and Wei, K.},
  journal={J. Sci. Comput.},
  volume={88},
  number={2},
  pages={41},
  year={2021},
  publisher={Springer}
}

@article{recht2010guaranteed,
	title = {{G}uaranteed {Minimum}-{Rank} {Solutions} of {Linear} {Matrix} {Equations} via {Nuclear} {Norm} {Minimization}},
	volume = {52},
	issn = {0036-1445, 1095-7200},
	language = {en},
	number = {3},
	urldate = {2025-10-27},
	journal = {SIAM Review},
	author = {Recht, Benjamin and Fazel, Maryam and Parrilo, Pablo A.},
	month = jan,
	year = {2010},
	pages = {471--501},
}

@article{liu2010interior,
	title = {{I}nterior-{Point} {Method} for {Nuclear} {Norm} {Approximation} with {Application} to {System} {Identification}},
	volume = {31},
	issn = {0895-4798, 1095-7162},
	language = {en},
	number = {3},
	journal = {SIAM Journal on Matrix Analysis and Applications},
	author = {Liu, Zhang and Vandenberghe, Lieven},
	month = jan,
	year = {2010},
	pages = {1235--1256},
}

@misc{larsen2004propack,
  author       = {Larsen, Rasmus Munk},
  title        = {{PROPACK}: {S}oftware for {L}arge and {S}parse {SVD} {C}alculations},
  year         = {2004},
  howpublished = {\url{http://sun.stanford.edu/~rmunk/PROPACK/}}
}

@article{li2018randomized,
  title={{R}andomized {A}lgorithms for {D}istributed {C}omputation of {P}rincipal {C}omponent {A}nalysis and {S}ingular {V}alue {D}ecomposition},
  author={Li, Huamin and Kluger, Yuval and Tygert, Mark},
  journal={Advances in computational mathematics},
  volume={44},
  number={5},
  pages={1651},
  year={2018}
}

@article{lei2019analysis,
  title={{A}nalysis of {S}ingular {V}alue {T}hresholding {A}lgorithm for {M}atrix {C}ompletion},
  author={Lei, Yunwen and Zhou, Ding-Xuan},
  journal={Journal of Fourier Analysis and Applications},
  volume={25},
  number={6},
  pages={2957--2972},
  year={2019},
  publisher={Springer}
}

@book{nesterov2013introductory,
  title={{I}ntroductory {L}ectures on {C}onvex {O}ptimization: {A} {B}asic {C}ourse},
  author={Nesterov, Yurii},
  year={2013},
  publisher={Springer Science \& Business Media}
}

@misc{nostroDet,
      title={{C}onvergence {A}nalysis of the {I}nexact {S}ingular {V}alue {T}hresholding {A}lgorithm},
      author={Bellavia, Stefania and Bertini, Lisa and Palitta, Davide and Porcelli, Margherita},
      year={2026},
      eprint={2611.36103},
      archivePrefix={arXiv},
      primaryClass={math.NA},
  }

@book{borwein2006convex,
  title={{C}onvex {A}nalysis and {N}onlinear {O}ptimization: {T}heory and {E}xamples},
  author={Borwein, Jonathan and Lewis, Adrian},
  year={2006},
  publisher={Springer}
}

@article{clark1987short,
  title={{S}hort {P}roof of a {D}iscrete {G}ronwall {I}nequality},
  author={Clark, Dean S},
  journal={Discrete applied mathematics},
  volume={16},
  number={3},
  pages={279--281},
  year={1987},
  publisher={Elsevier}
}

@inproceedings{feng2018faster,
  title={{F}aster {M}atrix {C}ompletion {U}sing {R}andomized {SVD}},
  author={Feng, Xu and Yu, Wenjian and Li, Yaohang},
  booktitle={2018 IEEE 30th International conference on tools with artificial intelligence (ICTAI)},
  pages={608--615},
  year={2018},
  organization={IEEE}
}

\end{document}